\documentclass[10pt]{amsart}
\usepackage{geometry}
\usepackage[foot]{amsaddr}
\usepackage{amssymb,mathrsfs}
\usepackage{graphicx}

\newcommand{\norm}[1]{\left\lVert #1\right\rVert}
\newcommand{\abs}[1]{\left\lvert #1\right\rvert}
\newcommand{\ip}[1]{\left\langle #1 \right\rangle}
\newcommand{\pt}{\partial_t}
\newcommand{\px}{\partial_x}
\newcommand{\lap}{\partial_{xx}}
\newcommand{\vphi}{\varphi}
\newcommand{\diff}{\mathrm{d}}
\newcommand{\mb}{\mathcal{B}}
\newcommand{\mbh}{\mathcal{B}^{1/2}}
\newcommand{\mbih}{\mathcal{B}^{-1/2}}
\newcommand{\mm}{\mathcal{M}}
\newcommand{\real}{\mathrm{Re}}
\newcommand{\res}{\mathrm{res}}

\usepackage[hidelinks]{hyperref}

\theoremstyle{plain}
\newtheorem{theorem}{Theorem}[section]
\newtheorem{lemma}[theorem]{Lemma}
\newtheorem{proposition}[theorem]{Proposition}
\newtheorem{corollary}[theorem]{Corollary}

\theoremstyle{definition}
\newtheorem{assumption}{Assumption}

\theoremstyle{remark}
\newtheorem{remark}[theorem]{Remark}

\numberwithin{equation}{section}
\numberwithin{figure}{section}
\numberwithin{table}{section}

\begin{document}

\title[EWI for the NLSE with white noise potential]{Error estimates of an exponential wave integrator for the nonlinear Schr\"odinger equation with white noise potential}

\author[W. Bao]{Weizhu Bao}
\address{Department of Mathematics, National University of Singapore, Singapore 119076}
\email{matbaowz@nus.edu.sg}

\author[Z. Zhang]{Zhuohan Zhang}
\email{zhuohan.zhang@u.nus.edu}

\begin{abstract}
We establish error estimates of a filtered exponential wave integrator (EWI) for the one-dimensional periodic cubic nonlinear Schr\"odinger equation (NLSE) with a distributional potential $\xi\in\mathcal{C}^{-\alpha}(\mathbb{T})$ with $0<\alpha<1$, whose Fourier coefficients grow at most like $[\log(2+|k|)]^{\gamma}$ for some $0<\gamma<1$. This class of potentials includes the spatial white noise potential.
For initial data in $H^{2-\alpha}$, we prove that the EWI converges at order $(1-\alpha)^-$ in $L^2$-norm and $\frac{1}{2}(1-\alpha)^-$ in $H^1$-norm, where $s^-$ denotes $s-\varepsilon$ for an arbitrarily small $\varepsilon>0$. The $H^1$-order is optimal under this regularity assumption.
In particular, for the spatial white noise, which almost surely belongs to $\mathcal C^{-\alpha}(\mathbb T)$ for any $\alpha>\frac12$, the EWI converges at orders $\frac12^-$ and $\frac14^-$ in $L^2$- and $H^1$-norms, respectively. To the best of our knowledge, these are the first error bounds of a numerical method for the cubic NLSE with a spatial white noise potential. Three main ingredients are adopted in the proof: (i) the use of the Duhamel formula generated by the full Hamiltonian $-\partial_{xx}+\xi$ instead of by the Laplacian $-\partial_{xx}$ alone, to decompose the error, (ii) the use of shifted mass and energy norms equivalent to the $L^2$- and $H^1$-norms to establish the stability of the numerical scheme, and (iii) the use of a discrete normal form correction instead of an inverse inequality, to obtain the optimal $H^1$-norm error bound. Numerical results are reported to confirm our error estimates.
\end{abstract}

\maketitle


\vspace{0.5em}


\section{Introduction}\label{sec:intro}

Consider the following one-dimensional cubic nonlinear Schr\"odinger equation (NLSE) with a distributional potential:
\begin{equation}
    \label{eq:nlse}
    \begin{cases}
        i \pt \psi(t,x) = -\partial_{xx} \psi(t,x) + \xi(x) \psi(t,x) + \beta |\psi(t,x)|^2 \psi(t,x),  \qquad t>0,\\
        \psi(0,x) = \psi_0(x), 
    \end{cases}
\end{equation}
where $\psi:=\psi(t,x): \mathbb{R}^+ \times \mathbb{T} \to \mathbb{C}$ is the wave function with $\mathbb{T}=\mathbb{R}/(2\pi\mathbb{Z})$, $\beta \in \mathbb{R}$ is a constant characterizing the nonlinearity, $\psi_0(x)$ is the initial condition, and $\xi(x)$ is a real-valued distribution on $\mathbb{T}$, e.g., the spatial white noise. We require two deterministic conditions on $\xi$: it belongs to the H\"older--Besov space $\mathcal{C}^{-\alpha}(\mathbb{T})$ for some $0<\alpha<1$, and its Fourier coefficients grow at most like $[\log(2+|k|)]^{\gamma}$ for some $0<\gamma<1$; see Section~\ref{subsec:main_results} for the precise assumptions.

For the NLSE with a smooth potential, many numerical methods have been proposed and analyzed, including finite difference time domain methods \cite{delfour1981FiniteDifferenceSolutions,akrivis1993FiniteDifferenceDiscretization}, finite element methods \cite{sanzserna1984MethodsNumericalSolution,karakashian1993OptimalOrderError}, time-splitting methods \cite{weideman1986SplitStepMethods,jahnke2000ErrorBoundsExponential,besse2002OrderEstimatesTime,
lubich2008SplittingMethodsSchrodingerPoisson,eilinghoff2016FractionalErrorEstimates,bao2023ImprovedUniformError}, and exponential wave integrators (EWIs) \cite{celledoni2008SymmetricExponentialIntegrators,hochbruck2010ExponentialIntegrators,bao2026ErrorEstimatesExponential,bao2026OptimalErrorBounds}; see also \cite{antoine2013ComputationalMethodsDynamics,bao2013MathematicalTheoryNumerical} and references therein. For rough initial data, low regularity integrators have been developed by exploiting the dispersive and resonance structures of the equation \cite{ostermann2018LowRegularityExponentialtype,ostermann2021ErrorEstimatesFourier,bruned2022ResonancebasedSchemesDispersive,rousset2025ResonancesComputationalTool}. These analyses typically require the potential to be sufficiently smooth. 

In many applications, however, the potential is of low regularity, e.g., discontinuous potentials, singular potentials of Coulomb or inverse power type, and disorder potentials in the study of Anderson localization. For bounded potentials, Henning and Peterseim \cite{henning2017CrankNicolsonGalerkinApproximations} analyzed a Crank--Nicolson Galerkin method, and optimal error bounds were established for EWIs \cite{bao2024OptimalErrorBounds,bao2024ExplicitSymmetricExponential} and time-splitting methods \cite{bao2024OptimalErrorBoundsTimeSplitting,lin2024LawsonTimeSplittingExtended}. For unbounded potentials in $L^p+L^\infty$, Bao and Wang \cite{bao2026ErrorEstimatesExponential} analyzed a filtered EWI and obtained first-order convergence for the Coulomb potential in three dimensions, and Bao, Wang and Wu \cite{bao2026OptimalErrorBounds} extended the analysis to more singular potentials with optimal convergence orders depending on the singularity. In one dimension, the latter covers $L^1$ potentials with order $\frac{1}{2}^-$, which is also observed numerically for the $\delta$-potential. For the Schr\"odinger equation with Coulomb-type potentials, convergence rates of Trotter splittings were obtained in \cite{burgarth2024StrongErrorBounds,becker2026ConvergenceRatesTrotter}. Beyond function-valued potentials, Mauser, Wu and Zhao \cite{mauser2024CubicNonlinearSchrodinger} studied the cubic NLSE on $\mathbb{T}$ with potentials in Fourier--Lebesgue type spaces, whose roughest case consists of potentials with bounded Fourier coefficients and includes the $\delta$-potential, and proved an $L^2$-norm error bound of order $\frac{1}{4}^-$ for a low regularity integrator in this case.

Numerical methods have also been developed for Schr\"odinger equations with randomness. For stochastic Schr\"odinger equations driven by noise that is white in time, de Bouard and Debussche \cite{debouard2004SemidiscreteSchemeStochastic} studied a semi-discrete scheme, and error estimates have since been established for splitting schemes \cite{Liujie,Cui,brehier2023AnalysisSplittingScheme}, symplectic Runge--Kutta methods \cite{chen2016SymplecticRungeKutta} and exponential integrators \cite{anton2018ExponentialIntegratorsStochastic}. In these works, the noise is typically assumed to be sufficiently regular in space. A Crank--Nicolson scheme for the NLSE with white noise dispersion was analyzed in \cite{belaouar2015NumericalAnalysisNonlinear}. For the NLSE with time-independent random potentials, Zhao \cite{zhao2021NumericalIntegratorsContinuous} proposed low regularity integrators with error estimates for $H^2$ potentials, and Wu, Zhang and Zhao \cite{wu2024ErrorEstimateQuasiMonteCarlo} established error estimates for a quasi-Monte Carlo time-splitting pseudospectral method.

Despite this progress, the existing error estimates for time-independent potentials require the potential to be either a function or a distribution with bounded Fourier coefficients. This excludes the spatial white noise potential, which is the canonical model of a continuous disordered medium and leads to the continuous Anderson Hamiltonian \cite{fukushima1977SpectraSchrodingerOperator,labbe2019ContinuousAndersonHamiltonian,dumaz2024AndersonLocalization1d}. The white noise is neither a function nor a measure: it belongs to $\mathcal{C}^{-1/2-\varepsilon}(\mathbb{T})$ for all $\varepsilon>0$, and its Fourier coefficients are almost surely unbounded, growing like $\sqrt{\log(2+|k|)}$.

For the Schr\"odinger equation with spatial white noise potential, the well-posedness theory has been developed mainly in two dimensions, where the white noise belongs only to $\mathcal{C}^{-1-\varepsilon}$ for all $\varepsilon>0$ and a renormalization is needed. Debussche and Weber \cite{debussche2018SchrodingerEquationSpatial} solved the cubic NLSE on $\mathbb{T}^2$ by an exponential transform, which was extended to nonlinearities up to quartic order by Tzvetkov and Visciglia \cite{tzvetkov2023TwoDimensionalNonlinear} and to the full space $\mathbb{R}^2$ in \cite{debussche2019SolutionStochasticSchrodinger,debussche2024GlobalWellposedness2D}. Using paracontrolled calculus, Gubinelli, Ugurcan and Zachhuber \cite{gubinelli2020SemilinearEvolutionEquations} treated semilinear equations for the Anderson Hamiltonian on $\mathbb{T}^2$ and $\mathbb{T}^3$, and Mouzard and Zachhuber \cite{mouzard2026NonlinearSchrodingerEquations} recently considered the full space $\mathbb{R}^d$ with $d\leq 3$. In one dimension (1D), no renormalization is needed, and Debussche and Mouzard \cite{debussche2026PeriodicNonlinearSchrodinger} established the well-posedness of the periodic cubic NLSE with potentials in $\mathcal{C}^{-\alpha}(\mathbb{T})$ with $\alpha\in(0,1)$, including the white noise, together with invariant measures. To the best of our knowledge, no error estimate has been available for numerical methods for the NLSE with white noise potential in the literature.

In this paper, we establish error estimates of the filtered EWI for the NLSE \eqref{eq:nlse} under the above two conditions on the distributional potential $\xi$. For $\psi_0\in H^{2-\alpha}$, we prove that the EWI converges at orders $(1-\alpha)^-$ and $\frac{1}{2}(1-\alpha)^-$ in $L^2$- and $H^1$-norms, respectively; see Theorem~\ref{thm:main}. This immediately implies that the EWI converges at orders  $\frac{1}{2}^-$ and $\frac{1}{4}^-$ in $L^2$- and $H^1$-norms, respectively, almost surely for the spatial white noise; see Corollary~\ref{cor:main}. Compared with existing works in the literature, our analysis differs in three aspects. First, instead of regarding the potential as a perturbation of the Laplacian, we decompose the error by the Duhamel formula generated by the full Hamiltonian $-\lap+\xi$, so that the rough potential enters the error only through the comparison between the exact and numerical linear propagators. Second, since the filtered potential has an operator norm of order $\tau^{-\alpha/2}$ with $\tau>0$ as the time step size, a direct stability estimate in the $L^2$- or $H^1$-norm leads to an exponentially large factor. Instead, we construct shifted mass and energy norms equivalent to the $L^2$- and $H^1$-norms, under which the linear numerical propagator grows at most by a factor $1+C\tau(1+|\log\tau|)^\gamma$ per step with $C>0$ a generic constant independent of $\tau>0$; this is where the logarithmic growth of the Fourier coefficients of $\xi$ is used. Third, the $H^1$-norm error bound is obtained by a discrete normal form correction that exploits the oscillation of the local errors, instead of an inverse inequality, which would lose a factor $\tau^{-1/2}$ and yield no convergence when $1/2\leq \alpha<1$.

The rest of the paper is organized as follows. In Section~\ref{sec:main}, we present the filtered EWI and the main results, and decompose the error into the spatial filtering error and the time discretization error. Section~\ref{sec:spatial_filter} introduces a self-adjoint formulation of the filtered operator, proves the uniform boundedness of the exact and filtered propagators, and estimates the spatial filtering error. In Section~\ref{sec:time_discret}, we establish the stability of the linear propagator in shifted mass and energy norms, which are proven to be equivalent to the standard $L^2$- and $H^1$-norms, and then estimate the time discretization error of the linear propagator. Section~\ref{sec:full_est} combines all the previous results to prove the main theorem. We finally present some numerical results to verify the theoretical findings in Section~\ref{sec:numerics}, and conclude in Section~\ref{sec:conclusions}. Throughout the paper, the phrase ``for sufficiently small $\tau$'' means that there exists $\tau_0>0$ such that the statement holds for all $0<\tau\leq \tau_0$. For $s\in\mathbb{R}$, $s^-$ denotes $s-\varepsilon$ for an arbitrarily small $\varepsilon>0$, and all the associated constants, including $\tau_0$, may depend on $\varepsilon$. We denote by $C$ a generic positive constant independent of $\tau$ and the time index $n$, which may change from line to line, and by $C_s$ a generic positive constant depending on the parameter $s$. We write $A\lesssim B$ if $|A|\leq CB$, and $A\asymp B$ if $cB\leq |A|\leq CB$ for some generic constants $C\geq c>0$. In particular, the constant in an estimate stated for all $0\leq n\leq T/\tau$ is independent of $n$. We denote by $\mathcal{D}'(\mathbb{T})$ the space of distributions on $\mathbb{T}$, i.e., the dual of $C^\infty(\mathbb{T})$. For $f\in \mathcal{D}'(\mathbb{T})$, its Fourier coefficients are defined as $\widehat{f}(k)=(2\pi)^{-1}\int_{\mathbb{T}}f(x)e^{-ikx}\,\diff x$. We write $\langle k\rangle=(1+|k|^2)^{1/2}$ and denote by $\langle \px\rangle$ the Fourier multiplier with symbol $\langle k\rangle$. We denote by $\Delta_j$, $j\geq -1$, the Littlewood--Paley blocks on $\mathbb{T}$, where, for $j\geq 0$, $\Delta_j$ is the Fourier multiplier with symbol $\rho(2^{-j}k)$ for some $\rho\in C_c^\infty(\mathbb{R})$ supported in an annulus, and by $\mathcal{C}^s=B^s_{\infty,\infty}$ with $s\in\mathbb{R}$, the H\"older--Besov spaces. For details on Littlewood--Paley theory, we refer to \cite{bahouri2011FourierAnalysisNonlinear}. Finally, $\langle f,g\rangle=\int_{\mathbb{T}}f\,\overline{g}\,\diff x$ denotes the $L^2$ inner product with $\overline{g}$ denoting the complex conjugate of $g$, which is extended to the duality pairing between $H^{-s}$ and $H^{s}$ for $s>0$.


\section{The filtered exponential wave integrator and main results}\label{sec:main}

In this section, we present the filtered exponential wave integrator (EWI) and the main results, and then derive the error equation and decompose the error of the linear propagator.

\subsection{The filtered EWI}\label{subsec:scheme}
We consider the filtered EWI studied in \cite{bao2026ErrorEstimatesExponential,bao2026OptimalErrorBounds} for solving \eqref{eq:nlse}. Let $\tau>0$ be the time step size, $t_n=n\tau$ for $n=0,1,\ldots$, and let $\psi^n$ be the approximation of $\psi(t_n,\cdot)$. The filtered EWI reads
\begin{equation}\label{eq:scheme}
\begin{aligned}
    \psi^{n+1} &= e^{i\tau\partial_{xx}} \psi^n - i \tau \varphi_1(i\tau\partial_{xx}) \Pi_\tau \left( \xi \psi^n + \beta |\psi^n|^2 \psi^n \right), \quad n\geq 0, \\
    \psi^0 &= \Pi_{\tau} \psi_0,
\end{aligned}
\end{equation}
where $\varphi_1(z) = (e^{z} - 1)/z$ for $z\neq 0$ and $\varphi_1(0) = 1$, and $\Pi_\tau$ is the Fourier filter defined by
\begin{equation*}
    \widehat{\Pi_\tau f}(k) = \chi\left(\sqrt{\tau}\,k\right) \widehat{f}(k), \qquad \forall\,k\in\mathbb{Z}.
\end{equation*}
Here $\chi\in C_c^{\infty}(\mathbb{R})$ is a nonnegative cutoff function satisfying $\chi(x) = 1$ for $|x| \leq 1$ and $\chi(x) = 0$ for $|x| \geq 2$, so that $\Pi_\tau$ keeps the Fourier modes with $|k|\leq\tau^{-1/2}$ unchanged and removes those with $|k|\geq 2\tau^{-1/2}$.

\subsection{Main results}\label{subsec:main_results}
Throughout the paper, we assume that the potential $\xi$ is real-valued and satisfies the following two assumptions.

\begin{assumption}\label{assump1}
    The potential $\xi$ belongs to $\mathcal{C}^{-\alpha}(\mathbb{T})$ for some $\alpha\in(0,1)$.
\end{assumption}

\begin{assumption}\label{assump2}
    There exist constants $\gamma\in(0,1)$ and $C>0$ such that
    \begin{equation*}
        \abs{\widehat{\xi}(k)} \leq C \left[\log(2+|k|)\right]^\gamma, \qquad \forall\, k\in\mathbb{Z}.
    \end{equation*}
\end{assumption}

Under Assumption~\ref{assump1}, \eqref{eq:nlse} is locally well-posed in $H^\sigma(\mathbb{T})$ for $(1+\alpha)/6<\sigma<2-\alpha$ \cite{debussche2026PeriodicNonlinearSchrodinger}. Let $T_{\max}$ be the maximal existence time of the solution in $H^1(\mathbb{T})$. For $\psi_0\in H^{2-\alpha}(\mathbb{T})$, a standard persistence-of-regularity argument gives $\psi\in C([0,T_{\max});H^\sigma(\mathbb{T}))$ for all $0<\sigma<2-\alpha$. We take $\psi_0\in H^{2-\alpha}(\mathbb{T})$ and fix $0<T<T_{\max}$ throughout the paper.

We now present our main results on the error estimates of the filtered EWI \eqref{eq:scheme}.

\begin{theorem}\label{thm:main}
    Suppose Assumptions~\ref{assump1} and~\ref{assump2} hold, and let $\psi_0\in H^{2-\alpha}(\mathbb{T})$. Then there exists $\tau_0>0$ such that for any $0<\tau\leq\tau_0$,
    \begin{align*}
        \norm{\psi^n - \psi(t_n)}_{L^2} \lesssim \tau^{(1-\alpha)^-}, \qquad 
        \norm{\psi^n - \psi(t_n)}_{H^1} \lesssim \tau^{\frac{1}{2}(1-\alpha)^-}, \qquad \forall\, 0\leq n\leq T/\tau.
    \end{align*}
\end{theorem}

We remark here that the $H^1$-bound in Theorem~\ref{thm:main} is optimal, up to an arbitrarily small loss, for initial data in $H^{2-\alpha}$. Our main example is the spatial white noise potential, whose definition is recalled below. By Lemma~\ref{lem:white_noise}, the next corollary is a direct consequence of Theorem~\ref{thm:main}.

\begin{corollary}\label{cor:main}
    Let $\xi$ be the real spatial white noise on $\mathbb{T}$ and $\psi_0\in H^{3/2}(\mathbb{T})$. Then almost surely there exists $\tau_0>0$ such that for any $0<\tau\leq \tau_0$,
    \begin{align*}
        \norm{\psi^n - \psi(t_n)}_{L^2} \lesssim \tau^{\frac{1}{2}^-}, \qquad 
        \norm{\psi^n - \psi(t_n)}_{H^1} \lesssim \tau^{\frac{1}{4}^-}, \qquad \forall\, 0\leq n\leq T/\tau.
    \end{align*}
\end{corollary}

\begin{remark}\label{rem:assumptions}
    The two assumptions are compatible, but neither implies the other. On the one hand, each Fourier mode $k$ appears only in the Littlewood--Paley blocks $\Delta_j$ with $2^j\asymp\langle k\rangle$, and $|\widehat{\Delta_j\xi}(k)|\leq\|\Delta_j\xi\|_{L^\infty}$. Hence Assumption~\ref{assump1} only yields the polynomial growth
    \begin{equation*}
        \abs{\widehat{\xi}(k)} \lesssim \norm{\xi}_{\mathcal{C}^{-\alpha}} \ip{k}^{\alpha}, \qquad k\in\mathbb{Z}.
    \end{equation*}
    On the other hand, Assumption~\ref{assump2} 
    implies $\xi\in H^{-1/2-\varepsilon}$ for any $\varepsilon>0$. But the embedding $H^{-s}\hookrightarrow \mathcal{C}^{-s-1/2}$ for any $s>0$ only yields $\xi\in\mathcal{C}^{-1-\varepsilon}(\mathbb{T})$, which is weaker than $\xi\in\mathcal{C}^{-\alpha}$ since $0<\alpha<1$. While Assumption~\ref{assump1} suffices for the well-posedness of the continuous problem, Assumption~\ref{assump2} is required at the discrete level, where it controls the growth of the discrete mass and energy in the stability analysis of the scheme.
\end{remark}

We now recall the definition of the spatial white noise. Let $(\Omega,\mathcal{F},\mathbb{P})$ be a probability space. A real spatial white noise on $\mathbb{T}$ is a centered Gaussian random distribution $\xi$ on $\mathbb{T}$ such that
\begin{equation*}
    \mathbb{E}\left[\ip{\xi,\phi}\ip{\xi,\varphi}\right] = \int_{\mathbb{T}} \phi(x)\varphi(x)\,\diff x, \qquad \forall\, \phi,\varphi\in C^\infty(\mathbb{T};\mathbb{R});
\end{equation*}
see, e.g., \cite{hairer2014TheoryRegularityStructures,gubinelli2015ParacontrolledDistributionsSingular}. Equivalently, its Fourier coefficients $\{\widehat{\xi}(k)\}_{k\geq 0}$ are independent random variables and
\begin{equation}\label{eq:white_noise_fourier_coeff}
    \widehat{\xi}(0)\sim\mathcal{N}\Big(0,\frac{1}{2\pi}\Big), \qquad \widehat{\xi}(k)\sim\mathcal{CN}\Big(0,\frac{1}{2\pi}\Big), \qquad \widehat{\xi}(-k) = \overline{\widehat{\xi}(k)}, \qquad k\geq 1.
\end{equation}
We have the following lemma.

\begin{lemma}\label{lem:white_noise}
    The real spatial white noise on $\mathbb{T}$ almost surely satisfies Assumptions~\ref{assump1} and~\ref{assump2} with any $\alpha>1/2$ and $\gamma=1/2$, respectively.
\end{lemma}
\begin{proof}
    For Assumption~\ref{assump1}, it is well known that the spatial white noise $\xi$ almost surely belongs to $\mathcal{C}^{-\alpha}(\mathbb{T})$ for any $\alpha>1/2$; see, e.g., \cite{hairer2014TheoryRegularityStructures,gubinelli2015ParacontrolledDistributionsSingular}. For Assumption~\ref{assump2}, since the Fourier coefficients $\widehat{\xi}(k)$ are centered Gaussian random variables with $\mathbb{E}|\widehat{\xi}(k)|^2=1/(2\pi)$ for all $k\in\mathbb{Z}$, they satisfy a uniform tail bound, i.e., there exist $C_1,C_2>0$ such that
    \begin{equation*}
        \mathbb{P}\left(\abs{\widehat{\xi}(k)} > r \right) \leq C_1 e^{-C_2 r^2}, \qquad \forall\, r\geq 0,\ k\in\mathbb{Z}.
    \end{equation*}
    Choosing $C_3>0$ such that $C_3^2C_2>1$, we obtain
    \begin{equation*}
        \sum_{k\in\mathbb{Z}} \mathbb{P}\left(\abs{\widehat{\xi}(k)} > C_3[\log(2+|k|)]^{\frac{1}{2}} \right) \leq C\sum_{k\in\mathbb{Z}} \left(2+\abs{k}\right)^{-C_3^2C_2} < \infty.
    \end{equation*}
    By the Borel--Cantelli lemma, almost surely $|\widehat{\xi}(k)|\leq C_3[\log(2+|k|)]^{1/2}$ holds for all but finitely many $k\in\mathbb{Z}$. Since each of the remaining finitely many coefficients is finite, there exists a random constant $0<C_\xi<\infty$ such that, almost surely,
    \begin{equation*}
        \abs{\widehat{\xi}(k)} \leq C_\xi [\log(2+|k|)]^{\frac{1}{2}}, \qquad \forall\, k\in\mathbb{Z},
    \end{equation*}
    which is Assumption~\ref{assump2} with $\gamma=1/2$.
\end{proof}

\subsection{Error decomposition}\label{subsec:error_decomp}

We denote
\begin{equation}\label{eq:def_H_D_M}
    H := -\partial_{xx} + \xi, \qquad D_\tau := -i\tau\vphi_1\left(i\tau\lap\right), \qquad M_\tau := e^{i\tau\lap} + D_\tau\Pi_\tau(\xi \cdot),
\end{equation}
and write $F(\psi):= \beta|\psi|^2\psi$ for the nonlinear term. The exact solution satisfies the Duhamel formula
\begin{equation}\label{eq:duhamel}
    \psi(t) = e^{-itH}\psi_0 - i\int_0^t e^{-i(t-r)H}F(\psi(r))\diff r.
\end{equation}
Iterating the EWI \eqref{eq:scheme} gives
\begin{equation}\label{eq:accum_ewi}
    \psi^n = M_\tau^n \Pi_\tau\psi_0 + \sum_{j=0}^{n-1} M_\tau^{n-j-1} D_\tau \Pi_\tau F\left(\psi^j\right).
\end{equation}
Let $e^n := \psi^n-\psi(t_n)$ denote the error. Subtracting \eqref{eq:duhamel} with $t=t_n$ from \eqref{eq:accum_ewi}, we obtain the error equation
\begin{equation}\label{eq:error_equation}
    e^n = \mathcal{E}_0^n + \mathcal{E}_1^n + \mathcal{E}_2^n + \mathcal{E}_3^n + Z^n,
\end{equation}
where
{\allowdisplaybreaks
\begin{align*}
    \mathcal{E}_0^n &:= \left(M_\tau^n\Pi_\tau - e^{-it_nH}\right) \psi_0, \\
    \mathcal{E}_1^n &:= - i\tau \sum_{j=0}^{n-1} \left(M_\tau^{n-1-j} \Pi_\tau - e^{-i t_{n-1-j} H}\right) F\left(\psi(t_j)\right), \\
    \mathcal{E}_2^n &:= \sum_{j=0}^{n-1} M_\tau^{n-1-j} \Pi_\tau \left(D_\tau + i\tau I\right) F\left(\psi(t_j)\right), \\
    \mathcal{E}_3^n &:= i \sum_{j=0}^{n-1} \int_{0}^{\tau} e^{-i t_{n-1-j} H} \left[e^{-i(\tau-r)H}F\left(\psi(t_j+r)\right) - F\left(\psi(t_j)\right)\right] \diff r, \\
    Z^n &:= \sum_{j=0}^{n-1} M_\tau^{n-1-j} \Pi_\tau D_\tau \left[F\left(\psi^j\right) - F\left(\psi(t_j)\right)\right].
\end{align*}}
The main part of the analysis concerns the linear propagator error $M_\tau^n\Pi_\tau-e^{-it_nH}$ in $\mathcal{E}_0^n$ and $\mathcal{E}_1^n$. Let
\begin{equation*}
    H_\tau := -\lap + \Pi_\tau(\xi\,\cdot)
\end{equation*}
be the generator of the filtered equation $i\pt u = -\lap u + \Pi_\tau(\xi u)$, whose time discretization is the linear part of \eqref{eq:scheme}.
We then decompose
\begin{equation}\label{eq:prop_decomp}
    M_\tau^n\Pi_\tau - e^{-it_nH} = \underbrace{e^{-it_n H_\tau}\Pi_\tau - e^{-it_nH}}_{\mathrm{spatial\ filtering}} + \underbrace{(M_\tau^n - e^{-it_n H_\tau})\Pi_\tau}_{\mathrm{time\ discretization}}.
\end{equation}
The spatial filtering error is estimated in Section~\ref{sec:spatial_filter}, and the time discretization error in Section~\ref{sec:time_discret}. We then combine these estimates to obtain the full error bounds in Section~\ref{sec:full_est}.


\section{Estimates of the spatial filtering}\label{sec:spatial_filter}

In this section, we estimate the spatial filtering error $e^{-itH_\tau}\Pi_\tau-e^{-itH}$ in \eqref{eq:prop_decomp}. Since $H_\tau$ is not self-adjoint, we first symmetrize the filter. Let $Y_\tau=\Pi_\tau^{1/2}$ be the square root of the filter, i.e., the Fourier multiplier with symbol $\chi(\sqrt{\tau}\,k)^{1/2}$. We define
\begin{equation}\label{eq:def_Y_K}
    \xi_\tau := Y_\tau\xi Y_\tau, \qquad K_\tau := -\lap + \xi_\tau,
\end{equation}
where $\xi_\tau f = Y_\tau(\xi\, Y_\tau f)$. Since $Y_\tau$ commutes with $\lap$ and $Y_\tau^2=\Pi_\tau$, we have $H_\tau Y_\tau = Y_\tau K_\tau$, and hence
\begin{equation}\label{eq:eHt_Pi_eq_Y_eKt_Y}
    e^{-itH_\tau}\Pi_\tau = Y_\tau e^{-itK_\tau} Y_\tau.
\end{equation}
It therefore suffices to compare $e^{-itK_\tau}$ with $e^{-itH}$. The $L^2$-norm estimate follows from a frequency decomposition. The $H^1$-norm estimate is more delicate, since $\px$ does not commute with $e^{-itH}$: the commutator $[\px,H]f=(\px\xi)f$ involves a more singular distribution $\px\xi$. Instead, we construct in Section~\ref{subsec:energy_norms} energy norms that are equivalent to the $H^1$-norm and are preserved by $e^{-itH}$ and $e^{-itK_\tau}$, respectively. After introducing several frequency decomposition operators in Section~\ref{subsec:freq_decomp_op}, we establish the estimates of the spatial filtering error in Section~\ref{subsec:filt_est}.

\subsection{Self-adjointness and energy norms}\label{subsec:energy_norms}

In this subsection, we collect the properties of $H$ and $K_\tau$ needed in the subsequent analysis: self-adjointness and the energy norms (Lemma~\ref{lem:self_adjoint}), elliptic and resolvent estimates (Lemma~\ref{lem:ellip_est}), and uniform boundedness of the propagators (Lemma~\ref{lem:boundedness}).

Under Assumption~\ref{assump1}, we have $\xi\in\mathcal{C}^{-\alpha}\subset H^{-\mu}$ for any $\mu>\alpha$, since
\begin{equation*}
    \norm{\xi}_{H^{-\mu}}^2 \lesssim \sum_{j\geq -1} 2^{-2j\mu} \norm{\Delta_j \xi}_{L^2}^2 \lesssim \norm{\xi}^2_{\mathcal{C}^{-\alpha}} \sum_{j\geq -1} 2^{-2(\mu-\alpha)j} < \infty.
\end{equation*}
Let $\mu\in(\alpha,1)$. For $f \in H^\mu$ and $g \in H^1$, we have $\|\overline{f}g\|_{H^\mu}\lesssim\|f\|_{H^\mu}\|g\|_{H^1}$, since multiplication by $g$ is bounded on $L^2$ (as $H^1\hookrightarrow L^{\infty}$ in one dimension) and on $H^1$ (as $H^1$ is an algebra), and hence on $H^\mu$ by interpolation. Therefore, the products $\xi f$ and $\xi_\tau f$ can be defined by duality as
\begin{equation*}
    \ip{\xi f, g} = \ip{\xi, \overline{f}g}, \qquad
    \ip{\xi_\tau f, g} = \ip{\xi, \overline{Y_\tau f}\,Y_\tau g}.
\end{equation*}
Moreover, for $V\in\{\xi, \xi_\tau\}$ and any $\mu\in(\alpha,1)$, we have
\begin{align}\label{eq:pair_bound}
    \abs{\ip{Vf, g}} \lesssim \norm{\xi}_{H^{-\mu}} \norm{f}_{H^\mu} \norm{g}_{H^1}, \qquad
    \norm{Vf}_{H^{-\mu}} \lesssim \norm{\xi}_{H^{-\mu}} \norm{f}_{H^1},
\end{align}
where the constants depend on $\mu$ but not on $\tau$. For a constant $\lambda_0\geq 1$ to be fixed in Lemma~\ref{lem:self_adjoint}, we define the operators
\begin{equation}\label{eq:def_B}
    B = -\lap + \lambda_0 + \xi, \qquad B_\tau = -\lap + \lambda_0 + \xi_\tau, \qquad B,B_\tau: H^1 \to H^{-1},
\end{equation}
through the sesquilinear forms
\begin{equation*}
    \ip{\mathcal{B}f,g} = \mathfrak{l}_{V}(f,g) := \ip{\px f, \px g} + \lambda_0\ip{f,g} + \ip{Vf, g}, \qquad f,g\in H^1,
\end{equation*}
where $(\mathcal{B},V)=(B,\xi)$ or $(B_\tau,\xi_\tau)$. We consider the parts of $B$ and $B_\tau$ in $L^2$, i.e.,
\begin{equation*}
    \mathcal{B}: D(\mathcal{B})\subset L^2 \to L^2, \qquad D(\mathcal{B}) = \left\{ f\in H^1: \mathcal{B}f \in L^2 \right\},
\end{equation*}
whose square roots define the energy norms $\|\mathcal{B}^{1/2}f\|_{L^2}$.

\begin{lemma}\label{lem:self_adjoint}
    There exist constants $\lambda_0\geq 1$ and $C\geq 1$ independent of $\tau$ such that, for $(\mathcal{B},V)=(B,\xi)$ or $(B_\tau,\xi_\tau)$,
    \begin{equation}\label{eq:coercive}
        \frac{1}{2}\norm{f}_{H^1}^2 + \norm{f}_{L^2}^2 \leq \mathfrak{l}_V(f,f) \leq C \norm{f}_{H^1}^2, \qquad f\in H^1.
    \end{equation}
    Moreover, $\mathcal{B}: D(\mathcal{B})\subset L^2 \to L^2$ is a self-adjoint operator with $\mathcal{B}\geq I$, and
    \begin{equation}\label{eq:B^1/2}
        D\left(\mathcal{B}^{\frac{1}{2}}\right) = H^1, \qquad \norm{\mathcal{B}^{\frac{1}{2}} f}_{L^2}^2 = \mathfrak{l}_V(f,f) \asymp \norm{f}_{H^1}^2.
    \end{equation}
\end{lemma}
\begin{proof}
    Fix $\mu\in(\alpha,1)$. By \eqref{eq:pair_bound}, the interpolation inequality and Young's inequality, we have
    \begin{equation*}
        \abs{\ip{Vf, f}} \lesssim \norm{f}_{H^1}\norm{f}_{H^\mu} \lesssim \norm{f}_{H^1}^{1+\mu} \norm{f}_{L^2}^{1-\mu} \leq \frac{1}{2} \norm{f}_{H^1}^2 + C \norm{f}_{L^2}^2.
    \end{equation*}
    Hence, the lower bound in \eqref{eq:coercive} holds for a sufficiently large $\lambda_0\geq 1$, and the upper bound then holds for some $C\geq 1$ depending on $\lambda_0$, both independent of $\tau$.

    Since $\xi$ is real-valued and $Y_\tau$ is self-adjoint, the form $\langle Vf,f\rangle$ is real-valued, i.e., Hermitian. The above estimate shows that it is relatively form bounded, with relative bound $1/2<1$, with respect to the quadratic form $\|\px f\|_{L^2}^2$ of $-\lap$, whose form domain is $H^1$. Hence, by the KLMN theorem \cite[Theorem 6.24]{Teschl2014}, $\mathfrak{l}_V$ is a closed semi-bounded form on $H^1$. By \cite[Theorem 2.14]{Teschl2014}, it corresponds to a unique self-adjoint operator, which is exactly $\mathcal{B}$ with the domain $D(\mathcal{B})$ given above, and the form domain of $\mathcal{B}$ is $H^1$. Moreover, \eqref{eq:coercive} gives $\mathcal{B}\geq I$. Since the form domain of $\mathcal{B}\geq 0$ is $D(\mathcal{B}^{1/2})$ and its quadratic form is $\|\mathcal{B}^{1/2}f\|_{L^2}^2$ \cite[(3.52)--(3.53)]{Teschl2014}, we obtain \eqref{eq:B^1/2}.
\end{proof}

We next establish elliptic and resolvent estimates for $\mathcal{B}$. By \eqref{eq:coercive} and the Lax--Milgram theorem, $\mathcal{B}+\lambda: H^1\to H^{-1}$ is an isomorphism for every $\lambda\geq 0$, and its inverse extends the resolvent $(\mathcal{B}+\lambda)^{-1}$ to $H^{-1}$. Moreover, since $D(\mb)$ is dense in $H^1$, identities on $D(\mb)$ between operators bounded from $H^1$ to $H^{-1}$, such as $\mb e^{-it\mb}=e^{-it\mb}\mb$ and $\mbh=\mbih\mb$, extend to $H^1$ by continuity.

\begin{lemma}\label{lem:ellip_est}
    Let $\mathcal{B}\in\{B,B_\tau\}$. For $1\leq s<2-\alpha$ and $f\in H^s$, we have
    \begin{equation}\label{eq:elliptic_est}
        \norm{\mathcal{B} f}_{H^{s-2}} \asymp \norm{f}_{H^s}, \qquad
        \norm{\mathcal{B}^{\frac{1}{2}}f}_{H^{s-1}} \lesssim \norm{f}_{H^s}.
    \end{equation}
    Moreover, for $\lambda\geq 0$ and $\theta\in[0,1]$, we have
    \begin{equation}\label{eq:resolvent_est}
        \norm{\left(\mb+\lambda\right)^{-1}f}_{L^2} \lesssim (1+\lambda)^{-1+\frac{\theta}{2}}\norm{f}_{H^{-\theta}}, \qquad
        \norm{\left(\mb+\lambda\right)^{-1}f}_{H^1} \lesssim (1+\lambda)^{-1}\norm{f}_{H^1},
    \end{equation}
    where the constants are independent of $\lambda$.
\end{lemma}
\begin{proof}
    Given $1\leq s<2-\alpha$, we fix $\mu\in(\alpha,1)$ such that $s-2\leq -\mu$. To prove the first estimate in \eqref{eq:elliptic_est}, let $g\in H^{s-2}\subset H^{-1}$ and let $f\in H^1$ solve $\mathcal{B}f=g$. By \eqref{eq:coercive},
    \begin{equation*}
        \norm{f}_{H^1}^2 \lesssim \abs{\ip{g,f}} \leq \norm{g}_{H^{s-2}} \norm{f}_{H^{2-s}} \leq \norm{g}_{H^{s-2}} \norm{f}_{H^1}.
    \end{equation*}
    Therefore, $\|f\|_{H^1}\lesssim\|g\|_{H^{s-2}}$. Since $s-2\leq -\mu$, \eqref{eq:pair_bound} gives $\|Vf\|_{H^{s-2}}\lesssim \|f\|_{H^1} \lesssim \|g\|_{H^{s-2}}$. Applying $(I-\lap)^{-1}$ to both sides of $(I-\lap)f = g + (1-\lambda_0) f - Vf$ therefore gives
    \begin{equation*}
        \norm{f}_{H^s} \leq \norm{g}_{H^{s-2}} + \abs{1-\lambda_0} \norm{f}_{H^{s-2}} + \norm{Vf}_{H^{s-2}} \lesssim \norm{g}_{H^{s-2}}.
    \end{equation*}
    Conversely, $\|g\|_{H^{s-2}}\lesssim \|f\|_{H^s}$ follows directly from \eqref{eq:pair_bound}. This proves the first estimate in \eqref{eq:elliptic_est}.

    For the second estimate in \eqref{eq:elliptic_est}, note that $\mathcal{B}^{-1/2}: L^2\to D(\mbh)= H^1$ is well defined as the inverse of $\mathcal{B}^{1/2}$, and \eqref{eq:B^1/2} gives
    \begin{equation*}
        \norm{\mb^{-\frac{1}{2}} f}_{H^1}\lesssim \norm{\mb^{\frac{1}{2}}\mb^{-\frac{1}{2}} f}_{L^2} = \norm{f}_{L^2}.
    \end{equation*}
    Self-adjointness of $\mbih$ then yields
    \begin{align*}
        \norm{\mb^{-\frac{1}{2}} f}_{L^2} = \sup_{\norm{v}_{L^2}\leq 1} \abs{\ip{f, \mb^{-\frac{1}{2}} v}} \leq \norm{f}_{H^{-1}} \sup_{\norm{v}_{L^2}\leq 1} \norm{\mb^{-\frac{1}{2}} v}_{H^1} \lesssim \norm{f}_{H^{-1}}.
    \end{align*}
    Hence, $\mbih$ extends to a bounded operator from $H^{-1}$ to $L^2$. Interpolating between the bounds $H^{-1}\to L^2$ and $L^2\to H^1$ \cite[Chapter~4, \S2 and \S3]{Taylor2023PDE1}, we obtain
    \begin{equation}\label{eq:inv_B_est}
        \norm{\mb^{-\frac{1}{2}} f}_{H^{s-1}} \lesssim \norm{f}_{H^{s-2}}, \qquad 1\leq s\leq 2.
    \end{equation}
    Consequently, by \eqref{eq:inv_B_est} and the first estimate in \eqref{eq:elliptic_est},
    \begin{equation*}
        \norm{\mb^{\frac{1}{2}} f}_{H^{s-1}} = \norm{\mb^{-\frac{1}{2}} \mb f}_{H^{s-1}} \lesssim \norm{\mb f}_{H^{s-2}} \lesssim \norm{f}_{H^s},
    \end{equation*}
    which completes the proof of \eqref{eq:elliptic_est}.

    We now turn to \eqref{eq:resolvent_est}. For the $L^2$-norm estimate, let $u=(\mb+\lambda)^{-1}f\in H^1$. Note that $\langle k\rangle^{2\theta}\leq (\langle k\rangle^2+\lambda)(1+\lambda)^{\theta-1}$ for $\theta\in[0,1]$. Then by \eqref{eq:coercive},
    \begin{equation*}
        \norm{u}_{H^\theta} \leq (1+\lambda)^{\frac{\theta-1}{2}}\left(\norm{u}_{H^1}^2+\lambda\norm{u}_{L^2}^2\right)^{\frac{1}{2}}\lesssim (1+\lambda)^{\frac{\theta-1}{2}} \ip{(\mb+\lambda)u, u}^{\frac{1}{2}}.
    \end{equation*}
    On the other hand,
    \begin{equation*}
        \ip{(\mb+\lambda)u, u}= \ip{f,u} \leq \norm{f}_{H^{-\theta}}\norm{u}_{H^\theta} \lesssim \norm{f}_{H^{-\theta}} (1+\lambda)^{\frac{\theta-1}{2}} \ip{(\mb+\lambda)u, u}^{\frac{1}{2}}.
    \end{equation*}
    Since $\langle \mb u,u\rangle\geq \|u\|_{L^2}^2$, it follows that
    \begin{equation*}
        (1+\lambda)\norm{u}_{L^2}^2 \leq \ip{(\mb+\lambda)u, u} \lesssim (1+\lambda)^{\theta-1}\norm{f}_{H^{-\theta}}^2,
    \end{equation*}
    which proves the $L^2$-norm estimate. For the $H^1$-norm estimate, \eqref{eq:B^1/2} gives, for $f\in H^1$,
    \begin{equation*}
        \norm{(\mb+\lambda)^{-1}f}_{H^1} \lesssim \norm{(\mb+\lambda)^{-1}\mbh f}_{L^2} \leq (1+\lambda)^{-1}\norm{\mbh f}_{L^2} \lesssim (1+\lambda)^{-1}\norm{f}_{H^1},
    \end{equation*}
    which completes the proof.
\end{proof}

Finally, we show that the propagators $e^{-itH}$ and $e^{-itK_\tau}$ are bounded on $H^s$ uniformly in $t$ and $\tau$. These bounds will be used to control the Fourier tails along both flows.

\begin{lemma}\label{lem:boundedness}
    For $|s|<2-\alpha$, we have
    \begin{equation*}
        \sup_{0\leq t\leq T} \left( \norm{e^{-itH}f}_{H^s} + \norm{e^{-itK_\tau}f}_{H^s} \right) \leq C \norm{f}_{H^s},
    \end{equation*}
    where the constant $C$ depends on $s$ but not on $\tau$.
\end{lemma}
\begin{proof}
    Let $\mathcal{B}\in\{B,B_\tau\}$. Since $\mathcal{B}$ is self-adjoint, $e^{-it(\mb-\lambda_0)}$ is a strongly continuous unitary group on $L^2$ \cite[Theorem 5.1]{Teschl2014}, which commutes with $\mbh$. Hence, by \eqref{eq:B^1/2},
    \begin{equation*}
        \norm{e^{-it(\mb-\lambda_0)}f}_{H^1} \lesssim \norm{e^{-it(\mb-\lambda_0)}\mbh f}_{L^2} = \norm{\mbh f}_{L^2} \lesssim \norm{f}_{H^1}.
    \end{equation*}
    By duality, for any $g\in H^1$,
    \begin{align*}
        \abs{\ip{e^{-it(\mb-\lambda_0)}f, g}} = \abs{\ip{f, e^{it(\mb-\lambda_0)}g}}
        \leq \norm{f}_{H^{-1}} \norm{e^{it(\mb-\lambda_0)}g}_{H^1}
        \lesssim \norm{f}_{H^{-1}} \norm{g}_{H^1},
    \end{align*}
    which gives the $H^{-1}$-norm bound. The bounds in $H^s$-norm for $-1\leq s\leq 1$ then follow by interpolation \cite[Chapter~4, \S2 and \S3]{Taylor2023PDE1}.

    Now let $1\leq s<2-\alpha$, so that $-1\leq s-2<0$. By the Lax--Milgram theorem and \eqref{eq:elliptic_est}, $\mb^{-1}: H^{s-2}\to H^s$ is bounded. Since $\mb$ commutes with $e^{-it(\mb-\lambda_0)}$, we have
    \begin{equation*}
        e^{-it(\mb-\lambda_0)} f = \mb^{-1}\mb e^{-it(\mb-\lambda_0)} f = \mb^{-1} e^{-it(\mb-\lambda_0)} \mb f.
    \end{equation*}
    Hence by \eqref{eq:elliptic_est} and the arguments above,
    \begin{equation*}
        \norm{e^{-it(\mb-\lambda_0)}f}_{H^s} \lesssim \norm{e^{-it(\mb-\lambda_0)}\mb f}_{H^{s-2}} \lesssim \norm{\mb f}_{H^{s-2}} \lesssim \norm{f}_{H^s}.
    \end{equation*}
    The case $-(2-\alpha)<s\leq -1$ follows again by duality, which completes the proof.
\end{proof}

\subsection{Frequency decomposition operators}
\label{subsec:freq_decomp_op}

We introduce several Fourier multipliers associated with the frequency threshold $\tau^{-1/2}$ of the filter $\Pi_\tau$. Define the low-frequency projections $P_\tau$ and $\widetilde{P}_\tau$ by
\begin{equation}\label{eq:freq_decomp_op}
    \widehat{P_\tau f}(k) = \mathbf{1}_{|k|\leq \tau^{-1/2}}(k)\widehat{f}(k), \qquad \widehat{\widetilde{P}_\tau f}(k) = \widehat{P_{4\tau} f}(k) = \mathbf{1}_{|k|\leq \frac{1}{2}\tau^{-1/2}}(k)\widehat{f}(k),
\end{equation}
and  the corresponding high-frequency projections by
\begin{equation*}
    Q_\tau = I - P_\tau, \qquad \widetilde{Q}_\tau=I-\widetilde{P}_\tau,
\end{equation*}
where $\mathbf{1}_\Omega$ denotes the characteristic function of the set $\Omega$.
The following lemma provides some preliminary inequalities needed in the subsequent analysis.

\begin{lemma}\label{lem:pre_ineq}
    Let $\xi$ satisfy Assumption~\ref{assump1}, and let $V\in\{\xi,\xi_\tau\}$, $P\in\{P_\tau,\widetilde{P}_\tau\}$ and $Q\in\{Q_\tau,\widetilde{Q}_\tau\}$. Then we have
    \begin{align}
        \label{eq:pre_ineq_4}
        &\norm{P(VPf)}_{L^2} \lesssim \tau^{-\frac{\alpha}{2}} \norm{f}_{L^2}, \qquad
        \norm{Q (V P f)}_{H^{-1}} \lesssim \tau^{\frac{1-\alpha}{2}} \norm{P f}_{L^2}, \\
        \label{eq:pre_ineq_3}
        &\norm{P(VQf)}_{L^2} \lesssim \tau^{\frac{1-\alpha}{2}} \norm{Qf}_{H^1}, \qquad
        \norm{V Q f}_{H^{-1}} \lesssim \tau^{\frac{1-\alpha}{2}} \norm{Q f}_{H^1}.
    \end{align}
\end{lemma}
\begin{proof}
    Since $Y_\tau$ commutes with $P$ and $Q$ and is bounded on every $H^s$ uniformly in $\tau$, the case $V=\xi_\tau$ follows from the case $V=\xi$. We therefore only consider $V=\xi$.

    Recall that $\Delta_j$ is the Fourier multiplier with symbol $\rho(2^{-j}k)$ for $j\geq 0$. Let $\theta>0$ be such that $\rho$ is supported in $\{|x|\geq\theta\}$, and let $J$ be the smallest integer with $\theta 2^J\geq 4\tau^{-1/2}$, so that $2^J\asymp\tau^{-1/2}$. We split $\xi=\xi_<+\xi_>$ with $\xi_<=\sum_{j<J}\Delta_j\xi$. Since $\|\Delta_j\xi\|_{L^\infty}\lesssim 2^{j\alpha}$ and $0<\alpha<1$,
    \begin{equation}\label{eq:proof_pre_ineq_1}
        \norm{\xi_<}_{L^\infty}\lesssim\tau^{-\frac{\alpha}{2}}, \qquad \sum_{j\geq J}2^{-j}\norm{\Delta_j\xi}_{L^\infty}\lesssim\tau^{\frac{1-\alpha}{2}}.
    \end{equation}
    Moreover, for $j\geq J$ and any $\vphi$ with frequencies $|k|\leq\tau^{-1/2}$, the product $(\Delta_j\xi)\vphi$ has frequencies $|k|\geq\frac34\theta 2^j>\tau^{-1/2}$. Finally, since $Q$ removes the frequencies $|k|\leq\frac12\tau^{-1/2}$,
    \begin{equation}\label{eq:proof_pre_ineq_2}
        \norm{Qf}_{H^{-1}}\leq 2\tau^{\frac12}\norm{Qf}_{L^2}, \qquad \norm{Qf}_{L^2}\leq 2\tau^{\frac12}\norm{Qf}_{H^1}.
    \end{equation}
By the frequency property above, $P(\Delta_j\xi\,Pf)=0$ for $j\geq J$. Hence $P(\xi Pf)=P(\xi_<Pf)$, and the first estimate in \eqref{eq:pre_ineq_4} follows from \eqref{eq:proof_pre_ineq_1}. For the second estimate in \eqref{eq:pre_ineq_4}, \eqref{eq:proof_pre_ineq_1} and \eqref{eq:proof_pre_ineq_2} give $\|Q(\xi_<Pf)\|_{H^{-1}}\lesssim\tau^{(1-\alpha)/2}\|Pf\|_{L^2}$. For $j\geq J$, the product $\Delta_j\xi\,Pf$ has frequencies $|k|\gtrsim 2^j$, so
    \begin{equation*}
        \norm{Q(\xi_>Pf)}_{H^{-1}}\lesssim\sum_{j\geq J}2^{-j}\norm{\Delta_j\xi}_{L^\infty}\norm{Pf}_{L^2}\lesssim\tau^{\frac{1-\alpha}{2}}\norm{Pf}_{L^2}.
    \end{equation*}
The first estimate in \eqref{eq:pre_ineq_3} follows from the second one in \eqref{eq:pre_ineq_4} by duality: for $g\in L^2$, since $\xi$ is real and $P,Q$ are self-adjoint,
    \begin{equation*}
        \abs{\ip{P(\xi Qf),g}}=\abs{\ip{Qf,Q(\xi Pg)}}\leq\norm{Qf}_{H^1}\norm{Q(\xi Pg)}_{H^{-1}}\lesssim\tau^{\frac{1-\alpha}{2}}\norm{Qf}_{H^1}\norm{g}_{L^2}.
    \end{equation*}
For the second estimate in \eqref{eq:pre_ineq_3}, let $g\in H^1$ and $h=Qf$. By \eqref{eq:proof_pre_ineq_1} and \eqref{eq:proof_pre_ineq_2}, 
    \begin{equation*}
        \abs{\langle\xi_<h,g\rangle}\leq\|\xi_<\|_{L^\infty}\|h\|_{L^2}\|g\|_{L^2}\lesssim\tau^{(1-\alpha)/2}\|h\|_{H^1}\|g\|_{H^1}.
    \end{equation*}
    For $j\geq J$, let $S_j$ be the projection onto the frequencies $|k|\leq\theta 2^j/3$. Then $\langle\Delta_j\xi\,S_jh,S_jg\rangle=0$ by frequency support, and $\|(I-S_j)\vphi\|_{L^2}\lesssim 2^{-j}\|\vphi\|_{H^1}$. Hence
    \begin{align*}
        \abs{\ip{\Delta_j\xi\,h,g}} &\leq \norm{\Delta_j\xi}_{L^\infty}\left(\norm{(I-S_j)h}_{L^2}\norm{g}_{L^2}+\norm{h}_{L^2}\norm{(I-S_j)g}_{L^2}\right) \\
        &\lesssim 2^{-j}\norm{\Delta_j\xi}_{L^\infty}\norm{h}_{H^1}\norm{g}_{H^1},
    \end{align*}
    and summing over $j\geq J$ by \eqref{eq:proof_pre_ineq_1} completes the proof.
\end{proof}

\subsection{Error estimates of the spatial filtering}\label{subsec:filt_est}

We now turn to the spatial filtering error. We first give a lemma needed for the $L^2$-norm estimate.

\begin{lemma}\label{lem:filt_lem_1}
    Let $\mathcal{H} \in \{H,K_\tau\}$ and $f\in L^2$. Then, for sufficiently small $\tau$, we have
    \begin{align}  \label{eq:filt_lem_1_1}
        \sup_{0\leq t\leq T}\norm{Q_\tau e^{-it\mathcal{H}}\widetilde{P}_\tau f}_{H^1} \lesssim \tau^{\frac{1-\alpha}{2}} \norm{f}_{L^2}, \qquad 
        \sup_{0\leq t\leq T}\norm{Q_\tau e^{-it\mathcal{H}}\widetilde{P}_\tau f}_{L^2} \lesssim \tau^{1-\frac{\alpha}{2}} \norm{f}_{L^2}.
    \end{align}
\end{lemma}
\begin{proof}
    Fix $t\in[0,T]$.
    Since $e^{-it\mathcal{H}}=e^{-it(\mathcal{B}-\lambda_0)}=e^{i\lambda_0t}e^{-it\mathcal{B}}$ for $(\mathcal{H},\mathcal{B})=(H,B)$ or $(K_\tau, B_\tau)$, it suffices to consider $Q_\tau e^{-it\mb}\widetilde{P}_\tau f$. Since $\lambda_0\geq 1$, the operator $-\lap+\lambda_0$ is invertible. Writing $\mb=-\lap+\lambda_0+V$ with $(\mb,V)=(B,\xi)$ or $(B_\tau,\xi_\tau)$ and using that $\mb$ commutes with $e^{-it\mb}$, we obtain the identity
    \begin{equation*}
    \begin{aligned}
        Q_\tau e^{-it\mb} \widetilde{P}_\tau f = \mathcal{I}_1 + \mathcal{I}_2 - \mathcal{I}_3,
    \end{aligned}
    \end{equation*}
    where
    \begin{equation*}
    \begin{aligned}
        \mathcal{I}_1 &= \tau^{-1} (-\lap+\lambda_0)^{-1} Q_\tau e^{-it\mb} (\tau \widetilde{P}_\tau \mb \widetilde{P}_\tau f), \\
        \mathcal{I}_2 &= (-\lap+\lambda_0)^{-1}Q_\tau e^{-it\mb} \widetilde{Q}_\tau V \widetilde{P}_\tau f, \\
        \mathcal{I}_3 &= (-\lap+\lambda_0)^{-1} Q_\tau V e^{-it\mb} \widetilde{P}_\tau f.
    \end{aligned}
    \end{equation*}
    For $\mathcal{I}_1$, since $(k^2+\lambda_0)^{-1}\leq\tau$ for $|k|>\tau^{-1/2}$, we have
    \begin{equation}\label{eq:proof_lem_QePf_1}
        \norm{\mathcal{I}_1}_{H^1} \leq \norm{Q_\tau e^{-it\mb} (\tau \widetilde{P}_\tau \mb \widetilde{P}_\tau f)}_{H^1}.
    \end{equation}
    For $\mathcal{I}_2$, since $\lambda_0\geq 1$, we have
    \begin{equation}\label{eq:proof_lem_QePf_2}
        \norm{(-\lap+\lambda_0)^{-1}Q_\tau f}_{H^1} \leq \norm{f}_{H^{-1}}.
    \end{equation}
    Hence, by Lemmas~\ref{lem:boundedness} and~\ref{lem:pre_ineq},
    \begin{equation}\label{eq:proof_lem_QePf_3}
    \begin{aligned}
        \norm{\mathcal{I}_2}_{H^1} \leq \norm{e^{-it\mb} \widetilde{Q}_\tau V \widetilde{P}_\tau f}_{H^{-1}} \leq C \norm{\widetilde{Q}_\tau V \widetilde{P}_\tau f}_{H^{-1}} \leq C \tau^{\frac{1-\alpha}{2}} \norm{\widetilde{P}_\tau f}_{L^2}.
    \end{aligned}
    \end{equation}
    For $\mathcal{I}_3$, we split it into low- and high-frequency parts,
    \begin{align*}
        \mathcal{I}_3 &= (-\lap+\lambda_0)^{-1} Q_\tau V P_\tau e^{-it\mb} \widetilde{P}_\tau f + (-\lap+\lambda_0)^{-1} Q_\tau V Q_\tau e^{-it\mb} \widetilde{P}_\tau f \\
        &=: \mathcal{I}_{3,1} + \mathcal{I}_{3,2}.
    \end{align*}
    By \eqref{eq:proof_lem_QePf_2} and Lemmas~\ref{lem:pre_ineq} and~\ref{lem:boundedness}, we have
    \begin{align}\label{eq:proof_lem_QePf_4}
        \norm{\mathcal{I}_{3,1}}_{H^1} \leq \norm{Q_\tau V P_\tau e^{-it\mb} \widetilde{P}_\tau f}_{H^{-1}} \leq C \tau^{\frac{1-\alpha}{2}} \norm{P_\tau e^{-it\mb} \widetilde{P}_\tau f}_{L^2} \leq C\tau^{\frac{1-\alpha}{2}} \norm{\widetilde{P}_\tau f}_{L^2}.
    \end{align}
    Similarly, by \eqref{eq:proof_lem_QePf_2} and Lemma~\ref{lem:pre_ineq},
    \begin{equation}\label{eq:proof_lem_QePf_5}
        \norm{\mathcal{I}_{3,2}}_{H^1} \leq \norm{V Q_\tau e^{-it\mb} \widetilde{P}_\tau f}_{H^{-1}} \leq C\tau^{\frac{1-\alpha}{2}} \norm{Q_\tau e^{-it\mb} \widetilde{P}_\tau f}_{H^1}.
    \end{equation}
    Combining \eqref{eq:proof_lem_QePf_1}, \eqref{eq:proof_lem_QePf_3}, \eqref{eq:proof_lem_QePf_4} and \eqref{eq:proof_lem_QePf_5}, we obtain
    \begin{align*}
        \norm{Q_\tau e^{-it\mb} \widetilde{P}_\tau f}_{H^1} \leq&\, \norm{Q_\tau e^{-it\mb} (\tau \widetilde{P}_\tau \mb \widetilde{P}_\tau f)}_{H^1} + C \tau^{\frac{1-\alpha}{2}} \norm{\widetilde{P}_\tau f}_{L^2} + C\tau^{\frac{1-\alpha}{2}} \norm{Q_\tau e^{-it\mb} \widetilde{P}_\tau f}_{H^1}.
    \end{align*}
    For sufficiently small $\tau$, the last term can be absorbed into the left-hand side, which yields
    \begin{equation}\label{eq:proof_lem_QePf_6}
        \norm{Q_\tau e^{-it\mb} \widetilde{P}_\tau f}_{H^1} \leq 2 \norm{Q_\tau e^{-it\mb} (\tau \widetilde{P}_\tau \mb \widetilde{P}_\tau f)}_{H^1} + C \tau^{\frac{1-\alpha}{2}} \norm{\widetilde{P}_\tau f}_{L^2}.
    \end{equation}
    To close the estimate, we iterate \eqref{eq:proof_lem_QePf_6}. Let $g_0 = \widetilde{P}_\tau f$ and $g_{j+1}=\tau \widetilde{P}_\tau \mb g_j$. Since each $g_j$ lies in the range of $\widetilde{P}_\tau$, \eqref{eq:proof_lem_QePf_6} applies to $g_j$ and gives
    \begin{equation}\label{eq:proof_lem_QePf_7}
        \norm{Q_\tau e^{-it\mb} g_j}_{H^1} \leq 2 \norm{Q_\tau e^{-it\mb} g_{j+1}}_{H^1} + C \tau^{\frac{1-\alpha}{2}} \norm{g_j}_{L^2}.
    \end{equation}
    Since $\mb = -\lap +\lambda_0+V$ and $g_j=\widetilde{P}_\tau g_j$, \eqref{eq:pre_ineq_4} in Lemma~\ref{lem:pre_ineq} gives, for sufficiently small $\tau$,
    \begin{equation}\label{eq:proof_lem_QePf_8}
        \norm{g_{j+1}}_{L^2} \leq \left(\frac{1}{4}+\lambda_0\tau + C\tau^{1-\frac{\alpha}{2}}\right) \norm{g_j}_{L^2} \leq \frac{1}{3}\norm{g_j}_{L^2}.
    \end{equation}
    Applying \eqref{eq:proof_lem_QePf_7} successively to $g_0,\ldots,g_{_{J-1}}$ and using \eqref{eq:proof_lem_QePf_8}, we obtain
    \begin{equation}\label{eq:proof_lem_QePf_9}
        \norm{Q_\tau e^{-it\mb} g_0}_{H^1} \leq 2^J \norm{Q_\tau e^{-it\mb} g_{_J}}_{H^1} + C\tau^{\frac{1-\alpha}{2}} \sum_{j=0}^{J-1} \left(\frac{2}{3}\right)^j \norm{f}_{L^2}.
    \end{equation}
    Since $g_{_J}$ lies in the range of $\widetilde{P}_\tau$, Lemma~\ref{lem:boundedness} gives
    \begin{align}\label{eq:proof_lem_QePf_10}
        2^J\norm{Q_\tau e^{-it\mb} g_{_J}}_{H^1} &\leq C2^J \norm{g_{_J}}_{H^1} \leq C2^J \tau^{-\frac{1}{2}} \norm{g_{_J}}_{L^2} \leq C \tau^{-\frac{1}{2}} \left(\frac{2}{3}\right)^J \norm{f}_{L^2} \to 0 \quad\mathrm{as}\quad J\to\infty.
    \end{align}
    Since all the constants in the above estimates are independent of $t\in[0,T]$, letting $J \to \infty$ in \eqref{eq:proof_lem_QePf_9} and using \eqref{eq:proof_lem_QePf_10} proves the first estimate in \eqref{eq:filt_lem_1_1}. Finally, the second estimate in \eqref{eq:filt_lem_1_1} follows from the first one, since $\|Q_\tau f\|_{L^2}\leq\tau^{1/2}\|Q_\tau f\|_{H^1}$.
\end{proof}

Using Lemma~\ref{lem:filt_lem_1}, we now derive the $L^2$-norm estimate of $e^{-itK_\tau}-e^{-itH}$.

\begin{lemma}\label{lem:filt_lem_2}
    Let $\xi$ satisfy Assumption~\ref{assump1}, and let $s>0$ and $f\in H^s$. Then, for sufficiently small $\tau$, we have
    \begin{equation*}
        \sup_{0\leq t\leq T}\norm{\left(e^{-itK_\tau} - e^{-itH}\right)f}_{L^2} \lesssim \tau^{\min\{\frac{s}{2}, 1-\alpha\}} \norm{f}_{H^s}.
    \end{equation*}
\end{lemma}
\begin{proof}
    Let $G_\tau(t) := e^{-itK_\tau}-e^{-itH}$. We decompose
    \begin{equation*}
        G_\tau(t)f = P_\tau G_\tau(t)\widetilde{P}_\tau f + Q_\tau G_\tau(t)\widetilde{P}_\tau f + G_\tau(t)\widetilde{Q}_\tau f.
    \end{equation*}
    By Lemma~\ref{lem:boundedness}, we have
    \begin{equation}\label{eq:proof_prop_filt_2_1}
        \sup_{0\leq t\leq T} \norm{G_\tau(t)\widetilde{Q}_\tau f}_{L^2} \lesssim \norm{\widetilde{Q}_\tau f}_{L^2} \lesssim \tau^{\frac{s}{2}} \norm{f}_{H^s}.
    \end{equation}
    By \eqref{eq:filt_lem_1_1} in Lemma~\ref{lem:filt_lem_1},
    \begin{equation}\label{eq:proof_prop_filt_2_2}
        \sup_{0\leq t\leq T} \norm{Q_\tau G_\tau(t)\widetilde{P}_\tau f}_{L^2} \lesssim \tau^{1-\frac{\alpha}{2}} \norm{f}_{L^2} \leq \tau^{1-\frac{\alpha}{2}} \norm{f}_{H^s}.
    \end{equation}
    It remains to estimate the low-frequency part. A direct calculation gives
    \begin{align*}
        i\pt \left(P_\tau G_\tau(t)\widetilde{P}_\tau f\right) =&\, P_\tau H P_\tau \left(P_\tau G_\tau(t)\widetilde{P}_\tau f\right) + P_\tau \xi Y_\tau Q_\tau e^{-itK_\tau} \widetilde{P}_\tau f - P_\tau \xi Q_\tau e^{-itH} \widetilde{P}_\tau f.
    \end{align*}
    Since $P_\tau G_\tau(0)\widetilde{P}_\tau f=0$, the Duhamel formula implies
    \begin{equation*}
        P_\tau G_\tau(t)\widetilde{P}_\tau f = -i \int_0^t e^{-i(t-r)P_\tau H P_\tau} \left(P_\tau \xi Y_\tau Q_\tau e^{-irK_\tau} \widetilde{P}_\tau f - P_\tau \xi Q_\tau e^{-irH} \widetilde{P}_\tau f\right) \diff r.
    \end{equation*}
    The operator $e^{-i(t-r)P_\tau H P_\tau}$ is unitary since $P_\tau H P_\tau$ is Hermitian on the finite-dimensional range of $P_\tau$. Moreover, $Y_\tau$ commutes with $Q_\tau$ and is bounded on $H^1$ uniformly in $\tau$. Hence, applying \eqref{eq:pre_ineq_3} in Lemma~\ref{lem:pre_ineq} to the integrand and then \eqref{eq:filt_lem_1_1} in Lemma~\ref{lem:filt_lem_1}, we obtain
    \begin{equation}\label{eq:proof_prop_filt_2_3}
        \sup_{0\leq t\leq T} \norm{P_\tau G_\tau(t)\widetilde{P}_\tau f}_{L^2} \lesssim \tau^{1-\alpha} \norm{f}_{L^2} \leq \tau^{1-\alpha} \norm{f}_{H^s}.
    \end{equation}
    Combining \eqref{eq:proof_prop_filt_2_1}, \eqref{eq:proof_prop_filt_2_2} and \eqref{eq:proof_prop_filt_2_3} completes the proof.
\end{proof}

Lemma~\ref{lem:filt_lem_2} essentially gives the $L^2$-norm estimate of the spatial filtering error. For the $H^1$-norm estimate, we work with the energy norms and therefore need to control the difference between $B_\tau^{1/2}$ and $B^{1/2}$, which is the content of the next lemma.

\begin{lemma}\label{lem:filt_lem_3}
    For $1<\sigma<2-\alpha$ and $f\in H^\sigma$, we have
    \begin{equation*}
        \norm{\left(B_\tau^{\frac{1}{2}}-B^{\frac{1}{2}}\right)f}_{L^2} \lesssim \tau^{\frac{\sigma-1}{2}} \norm{f}_{H^\sigma}.
    \end{equation*}
\end{lemma}
\begin{proof}
    Let $q=(\alpha+2-\sigma)/2$ and $\theta=(\alpha+\sigma)/2$. Then $\alpha<q<\theta<1$ and $\theta>1/2$. Since $\xi\in\mathcal{C}^{-\alpha}\subset H^{-q}$, we have
    \begin{equation}\label{eq:proof_lem_filt_3_1}
        \norm{\xi f}_{H^{-\theta}} \lesssim \norm{f}_{H^q}, \qquad \norm{\xi f}_{H^{-q}} \lesssim \norm{f}_{H^1}.
    \end{equation}
    We first show that
    \begin{equation}\label{eq:proof_lem_filt_3_2}
        \norm{\left(B_\tau-B\right)f}_{H^{-\theta}} \lesssim \tau^{\frac{\sigma-1}{2}}\norm{f}_{H^1}.
    \end{equation}
    Indeed, using the identity
    \begin{equation*}
        B_\tau-B = \xi(Y_\tau-I) + (Y_\tau-I)\xi Y_\tau,
    \end{equation*}
    together with \eqref{eq:proof_lem_filt_3_1} and $\theta-q = \sigma-1$, we obtain
    \begin{align*}
        \norm{\left(B_\tau-B\right)f}_{H^{-\theta}} &\lesssim \norm{(Y_\tau-I)f}_{H^q} + \tau^{\frac{\theta-q}{2}}\norm{\xi Y_\tau f}_{H^{-q}} \lesssim \left(\tau^{\frac{1-q}{2}}+\tau^{\frac{\theta-q}{2}}\right) \norm{f}_{H^1} \lesssim \tau^{\frac{\sigma-1}{2}}\norm{f}_{H^1}.
    \end{align*}
    For $\mb \in \{B, B_\tau\}$ and $f\in H^1$, we use the resolvent formula for the square root
    \begin{equation*}
        \mb^{\frac{1}{2}}f = \frac{1}{\pi} \int_0^\infty \lambda^{-\frac{1}{2}} \mb(\mb+\lambda)^{-1}  f \diff \lambda,
    \end{equation*}
    which is \cite[(2.1)]{balakrishnan1960FractionalPowersClosed} for $f\in D(\mb)$ and, by the spectral theorem and the identity
    \begin{equation*}
        \int_0^\infty\lambda^{-\frac{1}{2}}\frac{a}{a+\lambda}\diff\lambda=\pi a^{\frac{1}{2}},
    \end{equation*}
    extends to $f\in D(\mbh)=H^1$ as an improper integral.
    A direct calculation then gives
    \begin{equation*}
        \left(B_\tau^{\frac{1}{2}}-B^{\frac{1}{2}}\right)f = \frac{1}{\pi} \int_0^\infty \lambda^{\frac{1}{2}} (B_\tau+\lambda)^{-1} (B_\tau-B) (B+\lambda)^{-1} f \diff \lambda.
    \end{equation*}
    Taking the $L^2$-norm and applying \eqref{eq:resolvent_est} and \eqref{eq:proof_lem_filt_3_2}, we obtain
    \begin{equation*}
        \norm{\left(B_\tau^{\frac{1}{2}}-B^{\frac{1}{2}}\right)f}_{L^2} \lesssim \tau^{\frac{\sigma-1}{2}} \norm{f}_{H^\sigma} \int_0^\infty \frac{\lambda^{\frac{1}{2}}}{(1+\lambda)^{2-\frac{\theta}{2}}} \diff \lambda,
    \end{equation*}
    where the integral is finite since $\theta<1$. This completes the proof.
\end{proof}

We are now ready to estimate the spatial filtering error in \eqref{eq:prop_decomp}.

\begin{proposition}\label{prop:filt_comp}
    Let $\xi$ satisfy Assumption~\ref{assump1}. For $1<\sigma<2-\alpha$ and $f\in H^\sigma$, we have
    \begin{align*}
        \sup_{0\leq t\leq T} \norm{\left(e^{-itH_\tau}\Pi_\tau-e^{-itH}\right)f}_{L^2} &\lesssim \tau^{\min\{\frac{\sigma}{2}, 1-\alpha\}} \norm{f}_{H^\sigma}, \\
        \sup_{0\leq t\leq T} \norm{\left(e^{-itH_\tau}\Pi_\tau-e^{-itH}\right)f}_{H^1} & \lesssim \tau^{\frac{\sigma-1}{2}} \norm{f}_{H^\sigma}.
    \end{align*}
\end{proposition}
\begin{proof}
    By \eqref{eq:eHt_Pi_eq_Y_eKt_Y}, we have the decomposition
    \begin{equation*}
        e^{-itH_\tau}\Pi_\tau - e^{-itH} = Y_\tau\left(e^{-itK_\tau} - e^{-itH}\right)Y_\tau + (Y_\tau-I)e^{-itH}Y_\tau + e^{-itH}(Y_\tau-I).
    \end{equation*}
    By Lemma~\ref{lem:boundedness}, the last two terms satisfy, for $0\leq s \leq 1$,
    \begin{align*}
        \norm{(Y_\tau-I)e^{-itH}Y_\tau f}_{H^s} \lesssim \tau^{\frac{\sigma-s}{2}} \norm{f}_{H^\sigma}, \qquad
        \norm{e^{-itH}(Y_\tau-I)f}_{H^s} \lesssim \tau^{\frac{\sigma-s}{2}} \norm{f}_{H^\sigma}.
    \end{align*}
    Since $Y_\tau$ is bounded on $H^s$ uniformly in $\tau$, it remains to estimate $e^{-itK_\tau}-e^{-itH}$. Its $L^2$-norm estimate is given by Lemma~\ref{lem:filt_lem_2}:
    \begin{equation*}
        \norm{\left(e^{-itK_\tau}-e^{-itH}\right)f}_{L^2} \lesssim \tau^{\min\{\frac{\sigma}{2}, 1-\alpha\}} \norm{f}_{H^\sigma}.
    \end{equation*}
    For the $H^1$-norm estimate, since $B_\tau^{1/2}$ commutes with $e^{-itK_\tau}$ and $B^{1/2}$ commutes with $e^{-itH}$, we have the identity
    \begin{align*}
        B_\tau^{\frac{1}{2}}\left(e^{-itK_\tau}-e^{-itH}\right) = \left(e^{-itK_\tau} - e^{-itH}\right)B^{\frac{1}{2}} - \left(B_\tau^{\frac{1}{2}}-B^{\frac{1}{2}}\right)e^{-itH} + e^{-itK_\tau}\left(B_\tau^{\frac{1}{2}}-B^{\frac{1}{2}}\right).
    \end{align*}
    By Lemmas~\ref{lem:self_adjoint}, \ref{lem:ellip_est}, \ref{lem:boundedness}, \ref{lem:filt_lem_2} and~\ref{lem:filt_lem_3}, we have for $0\leq t\leq T$,
    \begin{align*}
        &\norm{\left(e^{-itK_\tau}-e^{-itH}\right)f}_{H^1} \asymp \norm{B_\tau^{\frac{1}{2}}\left(e^{-itK_\tau}-e^{-itH}\right)f}_{L^2} \\
        &\ \leq \norm{\left(e^{-itK_\tau} - e^{-itH}\right)B^{\frac{1}{2}}f}_{L^2} 
        + \norm{\left(B_\tau^{\frac{1}{2}}-B^{\frac{1}{2}}\right)e^{-itH}f}_{L^2} + \norm{e^{-itK_\tau}\left(B_\tau^{\frac{1}{2}}-B^{\frac{1}{2}}\right)f}_{L^2} \\
        &\  \lesssim \tau^{\frac{\sigma-1}{2}} \left(\norm{B^{\frac{1}{2}}f}_{H^{\sigma-1}} + \norm{f}_{H^\sigma} \right) 
        \lesssim \tau^{\frac{\sigma-1}{2}} \norm{f}_{H^\sigma}.
    \end{align*}
    Combining the estimates above completes the proof.
\end{proof}


\section{Estimates of the time discretization}\label{sec:time_discret}

In this section, we estimate the time discretization error in \eqref{eq:prop_decomp}. Recall the linear numerical propagator $M_\tau$ defined in \eqref{eq:def_H_D_M}. As in Section~\ref{sec:spatial_filter}, we first symmetrize the filter and define
\begin{equation*}
    \mm_\tau = e^{i\tau\lap} + D_\tau\xi_\tau.
\end{equation*}
Since $Y_\tau$ commutes with $e^{i\tau\lap}$ and $D_\tau$ and $Y_\tau^2=\Pi_\tau$, we have $M_\tau Y_\tau = Y_\tau \mm_\tau$, and hence, in parallel with \eqref{eq:eHt_Pi_eq_Y_eKt_Y},
\begin{equation}\label{eq:M_Pi_eq_Y_M_Y}
    M_\tau^n\Pi_\tau=Y_\tau\mm_\tau^nY_\tau, \qquad n\geq 0.
\end{equation}
It therefore suffices to compare $\mm_\tau^n$ with $e^{-it_nK_\tau}$, for which we need the stability of $\mm_\tau$.

A direct estimate of $\mm_\tau$ does not yield stability, since $D_\tau\xi_\tau$ is only of size $O(\tau^{1-\alpha/2})$ in the $L^2$-norm and these contributions accumulate over $O(\tau^{-1})$ steps. We therefore construct in Section~\ref{subsec:shifted_norms} shifted mass and energy norms, which are equivalent to the $L^2$- and $H^1$-norms uniformly in $\tau$, and prove the stability of $\mm_\tau$ in these shifted norms in Section~\ref{subsec:stability}. The time discretization error is then estimated in Section~\ref{subsec:linear_error}.

\subsection{Shifted mass and energy norms}\label{subsec:shifted_norms}

For later use, we set
\begin{equation*}
    \omega_{\tau} = 1+\abs{\log\tau}.
\end{equation*}
Since $\chi(x)=0$ for $|x|\geq 2$, we have $Y_\tau=Y_\tau P_{\tau/4}=P_{\tau/4}Y_\tau$, where $P_{\tau/4}$ is the projection onto the frequencies $|k|\leq 2\tau^{-1/2}$ given by \eqref{eq:freq_decomp_op}. Hence $\xi_\tau f=Y_\tau P_{\tau/4}(\xi P_{\tau/4}Y_\tau f)$, and \eqref{eq:pre_ineq_4} in Lemma~\ref{lem:pre_ineq}, applied with $\tau/4$ in place of $\tau$ and $V=\xi$, gives the first bound in
\begin{equation}\label{eq:xi_fourier_est}
    \norm{\xi_\tau f}_{L^2} \lesssim \tau^{-\frac{\alpha}{2}}\norm{f}_{L^2}, \qquad \abs{(\xi_\tau)_{k,\ell}} \lesssim \omega_\tau^\gamma,
\end{equation}
where $(\xi_\tau)_{k,\ell} = \chi^{\frac{1}{2}}(\sqrt{\tau}k)\widehat{\xi}(k-\ell)\chi^{\frac{1}{2}}(\sqrt{\tau}\ell)$ denotes the matrix entries of $\xi_\tau$ in the Fourier basis. The second bound follows from Assumption~\ref{assump2}, since $(\xi_\tau)_{k,\ell}=0$ unless $|k|,|\ell|<2\tau^{-1/2}$. Next, we define the sesquilinear form
\begin{equation*}
    b_\tau(u,v) = 2\pi\sum_{k,\ell} p_{\tau,k\ell}\, \widehat{u}(\ell)\, \overline{\widehat{v}(k)},
\end{equation*}
where
\begin{equation*}
    p_{\tau,k\ell} = \begin{cases}
        -\frac{(\xi_\tau)_{k,\ell}}{e^{i\tau(k^2-\ell^2)}-1}, & k^2\neq \ell^2, \\
        0, & k^2=\ell^2.
    \end{cases}
\end{equation*}
Note that $p_{\tau,k\ell}=0$ unless $|k|,|\ell|\leq 2\tau^{-1/2}$, in which case $\tau|k^2-\ell^2|/2\leq 2$ and hence $|e^{i\tau(k^2-\ell^2)}-1| = 2 \sin(\tau|k^2-\ell^2|/2)\geq (\sin 2)\tau|k^2-\ell^2|/2$. Therefore, by \eqref{eq:xi_fourier_est},
\begin{equation}\label{eq:pt_est}
\begin{array}{ll}
    \abs{p_{\tau,k\ell}} \lesssim \frac{\omega_\tau^\gamma}{\tau |k^2-\ell^2|}  &\mathrm{for} \quad k^2\neq \ell^2 \quad \mathrm{and} \quad |k|,|\ell|\leq 2\tau^{-\frac{1}{2}}, \\
    p_{\tau,k\ell} = 0  &\mathrm{for}\quad |k|>2\tau^{-\frac{1}{2}} \quad \mathrm{or}\quad |\ell|>2\tau^{-\frac{1}{2}}.
\end{array}
\end{equation}
We will repeatedly use the following elementary bounds.

\begin{lemma}\label{lem:sum_bounds}
    For $k,\ell\in\mathbb{Z}$ with $k^2\neq \ell^2$, we have
    \begin{equation}\label{eq:kl_bound}
        \frac{\max\{\ip{k},\ip{\ell}\}}{\abs{k^2-\ell^2}} \lesssim \frac{1}{\abs{\abs{k}-\abs{\ell}}}.
    \end{equation}
    Moreover,
    \begin{equation}\label{eq:sum_bound}
        \sup_{k\in\mathbb{Z}} \sum_{\ell\in\mathbb{Z},\,\ell^2\neq k^2} \frac{1}{\abs{k^2-\ell^2}} \lesssim 1, \qquad
        \sup_{\abs{k}\leq 2\tau^{-1/2}} \sum_{\abs{\ell}\leq 2\tau^{-1/2},\,\ell^2\neq k^2} \frac{1}{\abs{\abs{k}-\abs{\ell}}} \lesssim \omega_\tau.
    \end{equation}
\end{lemma}
\begin{proof}
    Since $k^2\neq \ell^2$, we have $|k|+|\ell|\geq 1$, and hence $\max\{\langle k\rangle,\langle \ell\rangle\}\leq 1+|k|+|\ell|\leq 2(|k|+|\ell|)$. Then \eqref{eq:kl_bound} follows from $|k^2-\ell^2|=(|k|+|\ell|)\,||k|-|\ell||$. The first bound in \eqref{eq:sum_bound} is standard, and so is the second one for $k=0$. For $k\neq 0$, we have
    \begin{equation*}
        \sum_{\abs{\ell}\leq 2\tau^{-1/2},\,\ell^2\neq k^2} \frac{1}{\abs{\abs{k}-\abs{\ell}}} =
        \frac{1}{|k|} + 2\sum_{\ell=1}^{|k|-1} \frac{1}{|k|-\ell} + 2\sum_{\ell=|k|+1}^{2\tau^{-1/2}} \frac{1}{\ell-|k|}.
    \end{equation*}
    Each sum on the right-hand side is bounded by a harmonic sum with at most $2\tau^{-1/2}$ terms, and hence by $C\omega_\tau$.
\end{proof}

\begin{lemma}\label{lem:b_tau_bounds}
    The form $b_\tau$ satisfies
    \begin{align}   \label{eq:lem_bt_est_1}
        \abs{b_\tau(u,v)} \lesssim \tau^{-1}\omega_\tau^\gamma \norm{u}_{L^2}\norm{v}_{L^2}, \qquad
        \abs{b_\tau(u,v)} \lesssim \tau^{-1}\omega_\tau^{\gamma+1} \norm{u}_{L^2}\norm{v}_{H^{-1}}.
    \end{align}
\end{lemma}
\begin{proof}
    To prove the first estimate in \eqref{eq:lem_bt_est_1}, we apply \eqref{eq:pt_est}, \eqref{eq:sum_bound} and the Cauchy--Schwarz inequality to obtain
    \begin{equation*}
        \abs{b_\tau(u,v)} \lesssim \tau^{-1}\omega_\tau^\gamma \sum_{k^2\neq \ell^2} \frac{\abs{\widehat{v}(k)} \abs{\widehat{u}(\ell)}}{\abs{k^2-\ell^2}}\lesssim \tau^{-1}\omega_\tau^\gamma \norm{u}_{L^2} \norm{v}_{L^2}.
    \end{equation*}
    For the second estimate, we use \eqref{eq:pt_est}, \eqref{eq:kl_bound}, \eqref{eq:sum_bound} and the Cauchy--Schwarz inequality to get
    \begin{align*}
        \abs{b_\tau(u,v)} &\lesssim \tau^{-1}\omega_\tau^{\gamma} \sum_{\substack{k^2\neq \ell^2\\ \abs{k},\abs{\ell}\leq 2\tau^{-1/2}}} \frac{\ip{k}}{\abs{k^2-\ell^2}}\frac{\abs{\widehat{v}(k)}}{\ip{k}}\abs{\widehat{u}(\ell)} \lesssim \tau^{-1}\omega_\tau^{\gamma+1} \norm{u}_{L^2} \norm{v}_{H^{-1}}.
    \end{align*}
    This completes the proof.
\end{proof}

We further define the sesquilinear form
\begin{equation*}
    r_\tau(u,v) = -b_\tau(D_\tau u, v) - b_\tau(u, D_\tau v).
\end{equation*}

\begin{lemma}\label{lem:r_tau_bound}
    The form $r_\tau$ satisfies
    \begin{equation*}
        \abs{r_\tau(u,v)} \lesssim \tau^{\frac{1}{2}}\omega_\tau^{\gamma+1} \norm{u}_{L^2} \norm{v}_{L^2}.
    \end{equation*}
\end{lemma}
\begin{proof}
    In terms of Fourier coefficients, $r_\tau$ reads
    \begin{equation*}
        r_\tau(u,v) = -2\pi\sum_{k, \ell} \left(\overline{(D_\tau)_k}+(D_\tau)_\ell\right) p_{\tau,k\ell}\, \widehat{u}(\ell)\, \overline{\widehat{v}(k)},
    \end{equation*}
    where $(D_\tau)_k$ denotes the diagonal Fourier matrix entries of $D_\tau$. By definition, we have
    \begin{equation*}
        \abs{(D_\tau)_k+i\tau} \leq \int_0^\tau \abs{e^{-irk^2}-1} \diff r \leq \frac{1}{2}\tau^2 k^2.
    \end{equation*}
    Hence, by \eqref{eq:pt_est}, \eqref{eq:kl_bound} and $|k|,|\ell|\leq 2\tau^{-1/2}$,
    \begin{equation*}
        \abs{\left(\overline{(D_\tau)_k}+(D_\tau)_\ell\right) p_{\tau,k\ell}} \lesssim \tau\omega_\tau^{\gamma} \frac{k^2+\ell^2}{\abs{k^2-\ell^2}} \lesssim \tau^{\frac{1}{2}}\omega_\tau^{\gamma} \frac{1}{\abs{|k|-|\ell|}}.
    \end{equation*}
    Together with \eqref{eq:sum_bound} and the Cauchy--Schwarz inequality, this yields
    \begin{align*}
        \abs{r_\tau(u,v)} &\lesssim \tau^{\frac{1}{2}}\omega_\tau^{\gamma} \sum_{\substack{k^2\neq \ell^2\\ \abs{k},\abs{\ell}\leq 2\tau^{-1/2}}} \frac{\abs{\widehat{u}(\ell)} \abs{\widehat{v}(k)}}{\abs{|k|-|\ell|}} \lesssim \tau^{\frac{1}{2}}\omega_\tau^{\gamma+1} \norm{u}_{L^2} \norm{v}_{L^2},
    \end{align*}
    which completes the proof.
\end{proof}

We now define the shifted mass and energy by the quadratic forms
\begin{align}
    \label{eq:shifted_mass}
    \mathfrak{m}_\tau(f) &:= \norm{f}_{L^2}^2 + r_\tau(f,f), \\
    \label{eq:shifted_energy}
    \mathfrak{e}_\tau(f) &:= \ip{K_\tau f, f} + \lambda_0 \mathfrak{m}_\tau(f) + b_\tau\left(D_\tau K_\tau f, D_\tau K_\tau f\right),
\end{align}
where $K_\tau$ and $D_\tau$ are defined in \eqref{eq:def_Y_K} and \eqref{eq:def_H_D_M}, respectively, and $\lambda_0\geq 1$ is the constant fixed in Lemma~\ref{lem:self_adjoint}.
The next proposition shows that $\mathfrak{m}_\tau^{1/2}$ and $\mathfrak{e}_\tau^{1/2}$ are equivalent to the $L^2$- and $H^1$-norms, respectively, uniformly in $\tau$.

\begin{proposition}\label{prop:equiv_m_e_norms}
    For all sufficiently small $\tau>0$, the quadratic forms $\mathfrak{m}_\tau$ and $\mathfrak{e}_\tau$ defined in \eqref{eq:shifted_mass} and \eqref{eq:shifted_energy} satisfy
    \begin{equation*}
        \mathfrak{m}_\tau(f) \asymp \norm{f}_{L^2}^2, \qquad
        \mathfrak{e}_\tau(f) \asymp \norm{f}_{H^1}^2,
    \end{equation*}
    where the constants are independent of $\tau$.
\end{proposition}
\begin{proof}
    Since $\overline{p_{\tau,k\ell}}=p_{\tau,\ell k}$, the form $b_\tau$ is Hermitian, and hence so is $r_\tau$. Therefore, $\mathfrak{m}_\tau(f)$ and $\mathfrak{e}_\tau(f)$ are real. By Lemma~\ref{lem:r_tau_bound}, there exists a constant $C_1>0$ independent of $\tau$ such that
    \begin{equation}\label{eq:proof_prop_equiv_m_e_norms_1}
        \abs{r_\tau(f,f)} \leq C_1\tau^{\frac{1}{2}}\omega_\tau^{\gamma+1} \norm{f}_{L^2}^2.
    \end{equation}
    Since $\tau^{1/2}\omega_\tau^{\gamma+1}\to 0$ as $\tau\to 0$, we have $|r_\tau(f,f)|\leq \frac{1}{2}\|f\|_{L^2}^2$ for all sufficiently small $\tau$, which implies
    \begin{equation*}
        \frac{1}{2}\norm{f}_{L^2}^2 \leq \mathfrak{m}_\tau(f) \leq \frac{3}{2} \norm{f}_{L^2}^2.
    \end{equation*}
    This proves the equivalence for $\mathfrak{m}_\tau$.

    For $\mathfrak{e}_\tau$, by \eqref{eq:def_B} and \eqref{eq:shifted_mass}, we have
    \begin{equation*}
        \mathfrak{e}_\tau(f) = \ip{B_\tau f, f} + \lambda_0\, r_\tau(f,f) + b_\tau\left(D_\tau K_\tau f, D_\tau K_\tau f\right).
    \end{equation*}
    Since $\langle B_\tau f, f\rangle = \mathfrak{l}_{\xi_\tau}(f,f)$, the coercivity \eqref{eq:coercive} in Lemma~\ref{lem:self_adjoint} gives
    \begin{equation}\label{eq:proof_prop_equiv_m_e_norms_2}
        \frac{1}{2}\norm{f}_{H^1}^2 \leq \ip{B_\tau f, f} \leq C_2 \norm{f}_{H^1}^2,
    \end{equation}
    where $C_2$ is independent of $\tau$. It remains to show that the last two terms in $\mathfrak{e}_\tau(f)$ are small perturbations of $\langle B_\tau f, f\rangle$. To this end, we first note that
    \begin{align}
        \label{eq:D_K_f_est_1}
        &\norm{D_\tau K_\tau f}_{H^{-1}} \lesssim \tau \norm{K_\tau f}_{H^{-1}} \leq \tau\norm{-\lap f}_{H^{-1}} + \tau\norm{\xi_\tau f}_{H^{-1}} \lesssim \tau\norm{f}_{H^1}, \\
        \label{eq:D_K_f_est_2}
        &\norm{D_\tau K_\tau f}_{L^{2}} \leq \norm{D_\tau(-\lap)f}_{L^2} + \norm{D_\tau \xi_\tau f}_{L^2} \lesssim \tau^{\frac{1}{2}}\norm{f}_{H^1} + \tau^{1-\frac{\alpha}{2}}\norm{f}_{L^2} \lesssim \tau^{\frac{1}{2}}\norm{f}_{H^1},
    \end{align}
    where we have used \eqref{eq:pair_bound} in \eqref{eq:D_K_f_est_1} and \eqref{eq:xi_fourier_est} in \eqref{eq:D_K_f_est_2}.
    Then \eqref{eq:lem_bt_est_1} in Lemma~\ref{lem:b_tau_bounds}, \eqref{eq:D_K_f_est_1} and \eqref{eq:D_K_f_est_2} yield
    \begin{align*}
        \abs{b_\tau\left(D_\tau K_\tau f, D_\tau K_\tau f\right)} &\lesssim \tau^{-1}\omega_\tau^{\gamma+1} \norm{D_\tau K_\tau f}_{L^2} \norm{D_\tau K_\tau f}_{H^{-1}} \leq C_3 \tau^{\frac{1}{2}}\omega_\tau^{\gamma+1} \norm{f}_{H^1}^2,
    \end{align*}
    with $C_3$ independent of $\tau$. Combining this with \eqref{eq:proof_prop_equiv_m_e_norms_1} and $\|f\|_{L^2}\leq\|f\|_{H^1}$, we obtain
    \begin{equation*}
        \abs{\lambda_0\, r_\tau(f,f) + b_\tau\left(D_\tau K_\tau f, D_\tau K_\tau f\right)} \leq \left(\lambda_0\,C_1+C_3\right) \tau^{\frac{1}{2}}\omega_\tau^{\gamma+1} \norm{f}_{H^1}^2.
    \end{equation*}
    Since $\tau^{1/2}\omega_\tau^{\gamma+1}\to 0$ as $\tau\to 0$, we have $(\lambda_0C_1+C_3)\tau^{1/2}\omega_\tau^{\gamma+1}\leq 1/4$ for all sufficiently small $\tau$. Together with \eqref{eq:proof_prop_equiv_m_e_norms_2}, this gives
    \begin{equation*}
        \frac{1}{4}\norm{f}_{H^1}^2 \leq \mathfrak{e}_\tau(f) \leq \left(C_2+\frac{1}{4}\right) \norm{f}_{H^1}^2,
    \end{equation*}
    which proves the equivalence for $\mathfrak{e}_\tau$.
\end{proof}

\subsection{Stability of the linear propagator}\label{subsec:stability}

We now show in the next proposition that the shifted mass $\mathfrak{m}_\tau$ and energy $\mathfrak{e}_\tau$ grow at most by a factor $1+C\tau\omega_\tau^\gamma$ under each application of $\mm_\tau$. Together with the equivalence in Proposition~\ref{prop:equiv_m_e_norms}, this yields the stability of $\mm_\tau$ in the $L^2$- and $H^1$-norms; see Corollary~\ref{cor:accum_stability}.

\begin{proposition}\label{prop:one_step_stability}
    There exists a constant $C>0$ such that for all sufficiently small $\tau>0$,
    \begin{equation}\label{eq:prop_stability}
        \mathfrak{m}_\tau(\mm_\tau f) \leq \left(1+C\tau\omega_\tau^\gamma\right) \mathfrak{m}_\tau(f), \qquad
        \mathfrak{e}_\tau(\mm_\tau f) \leq \left(1+C\tau\omega_\tau^\gamma\right) \mathfrak{e}_\tau(f).
    \end{equation}
\end{proposition}
\begin{proof}
    By the definition of $b_\tau$, we have
    \begin{equation}\label{eq:proof_prop_stability_7}
        b_\tau\left(e^{i\tau\lap} u, e^{i\tau\lap} v\right) - b_\tau(u,v) = -\ip{\left(\xi_\tau-\xi_\tau^{\res}\right)u, v},
    \end{equation}
    where $\xi_\tau^\res$ denotes the resonant part of $\xi_\tau$ with Fourier matrix entries
    \begin{equation*}
        \left(\xi_\tau^\res\right)_{k,\ell} = \begin{cases}
            \left(\xi_\tau\right)_{k,\ell} = \chi^{\frac{1}{2}}(\sqrt{\tau}k)\widehat{\xi}(k-\ell)\chi^{\frac{1}{2}}(\sqrt{\tau}\ell), & k^2=\ell^2, \\
            0, & k^2\neq \ell^2.
        \end{cases}
    \end{equation*}
    Consequently, since $D_\tau$ commutes with $e^{i\tau\lap}$,
    \begin{equation*}
        r_\tau\left(e^{i\tau\lap} f, e^{i\tau\lap} f\right) - r_\tau(f,f) = 2 \real\ip{\left(\xi_\tau-\xi_\tau^\res\right)D_\tau f, f}.
    \end{equation*}
    Since $\mm_\tau f = e^{i\tau\lap}f + D_\tau\xi_\tau f$, using these two identities, the relation $D_\tau^*e^{i\tau\partial_{xx}}=-D_\tau$ and the definition of $\mathfrak m_\tau$, we obtain
    \begin{align}\label{eq:proof_prop_stability_0}
        &\mathfrak{m}_\tau(\mm_\tau f) - \mathfrak{m}_\tau(f) \notag\\
        &\ ={} -2 \real \ip{\xi_\tau^\res D_\tau f, f} + \norm{D_\tau \xi_\tau f}_{L^2}^2 
        + 2\real\, r_\tau\left(D_\tau\xi_\tau f, e^{i\tau\lap}f\right) + r_\tau \left(D_\tau\xi_\tau f, D_\tau\xi_\tau f\right).
    \end{align}
    The four terms on the right-hand side satisfy
    \begin{align}
        \label{eq:proof_prop_stability_1}
        &\abs{\ip{\xi_\tau^\res D_\tau f, f}} \lesssim \tau \omega_\tau^\gamma \norm{f}_{L^2}^2, \qquad
        \norm{D_\tau \xi_\tau f}_{L^2}^2 \lesssim \tau^{2-\alpha} \norm{f}_{L^2}^2, \\
        \label{eq:proof_prop_stability_3}
        &\abs{r_\tau\left(D_\tau\xi_\tau f, e^{i\tau\lap}f\right)} \lesssim \tau^{\frac{3-\alpha}{2}} \omega_\tau^{\gamma+1} \norm{f}_{L^2}^2, \quad
        \abs{r_\tau \left(D_\tau\xi_\tau f, D_\tau\xi_\tau f\right)} \lesssim \tau^{\frac{5}{2}-\alpha}\omega_\tau^{\gamma+1} \norm{f}_{L^2}^2.
    \end{align}
    For the first estimate in \eqref{eq:proof_prop_stability_1}, since $|(D_\tau)_k|\leq\tau$ and $\xi_\tau^\res$ only couples the modes $k$ and $\pm k$, \eqref{eq:xi_fourier_est} gives
    \begin{align*}
        \abs{\ip{\xi_\tau^\res D_\tau f, f}} &\leq 2\pi\tau \sum_{|k|\leq 2\tau^{-1/2}} \abs{\left((\xi_\tau)_{k,k}\widehat{f}(k) + (\xi_\tau)_{k,-k}\widehat{f}(-k)\right)\overline{\widehat{f}(k)}} \lesssim \tau \omega_\tau^\gamma \norm{f}_{L^2}^2.
    \end{align*}
    The second estimate in \eqref{eq:proof_prop_stability_1} follows from $|(D_\tau)_k|\leq\tau$ and \eqref{eq:xi_fourier_est}, and the bounds \eqref{eq:proof_prop_stability_3} then follow from Lemma~\ref{lem:r_tau_bound} and \eqref{eq:proof_prop_stability_1}. 
    
    Since $2-\alpha$, $(3-\alpha)/2$ and $5/2-\alpha$ are all larger than $1$, combining these bounds with \eqref{eq:proof_prop_stability_0} yields
    \begin{equation}\label{eq:proof_prop_stability_9}
        \abs{\mathfrak{m}_\tau(\mm_\tau f) - \mathfrak{m}_\tau(f)} \leq C \tau \omega_\tau^\gamma \norm{f}_{L^2}^2,
    \end{equation}
    which, together with Proposition~\ref{prop:equiv_m_e_norms}, proves the estimate for $\mathfrak{m}_\tau$ in \eqref{eq:prop_stability}.

    For $\mathfrak{e}_\tau$, we use $\mm_\tau = I+D_\tau K_\tau$, which also gives $D_\tau K_\tau\mm_\tau=\mm_\tau D_\tau K_\tau$. Hence,
    \begin{align}\label{eq:proof_prop_stability_5}
        \mathfrak{e}_\tau(\mm_\tau f) - \mathfrak{e}_\tau(f) =&\, \lambda_0\left[\mathfrak{m}_\tau(\mm_\tau f) - \mathfrak{m}_\tau(f)\right] + \ip{K_\tau\mm_\tau f, \mm_\tau f} - \ip{K_\tau f, f} \notag \\
        &+ b_\tau\left(\mm_\tau D_\tau K_\tau f, \mm_\tau D_\tau K_\tau f\right) - b_\tau\left(D_\tau K_\tau f, D_\tau K_\tau f\right).
    \end{align}
    Using $\mm_\tau = I+D_\tau K_\tau$ again, we have
    \begin{equation*}
        \ip{K_\tau\mm_\tau f, \mm_\tau f} - \ip{K_\tau f, f} = 2\real \ip{K_\tau f, D_\tau K_\tau f} + \ip{K_\tau D_\tau K_\tau f, D_\tau K_\tau f}.
    \end{equation*}
    Since the Fourier matrix entries of $D_\tau$ satisfy
    \begin{equation*}
        2 \real (D_\tau)_k + k^2 \abs{(D_\tau)_k}^2 = 0,
    \end{equation*}
    we obtain
    \begin{align*}
        2\real \ip{K_\tau f, D_\tau K_\tau f} &= 2\pi\sum_{k} 2\real (D_\tau)_k \abs{\widehat{K_\tau f}(k)}^2 = - 2\pi\sum_{k} k^2 \abs{(D_\tau)_k \widehat{K_\tau f}(k)}^2 \\
        &= - 2\pi\sum_k k^2 \abs{\widehat{D_\tau K_\tau f}(k)}^2 = \ip{\lap D_\tau K_\tau f, D_\tau K_\tau f},
    \end{align*}
    which implies the identity
    \begin{equation}\label{eq:proof_prop_stability_6}
        \ip{K_\tau\mm_\tau f, \mm_\tau f} - \ip{K_\tau f, f} = \ip{\xi_\tau D_\tau K_\tau f, D_\tau K_\tau f}.
    \end{equation}
    Inserting \eqref{eq:proof_prop_stability_7} and \eqref{eq:proof_prop_stability_6} into \eqref{eq:proof_prop_stability_5}, we obtain
    \begin{align}\label{eq:proof_prop_stability_8}
        \mathfrak{e}_\tau(\mm_\tau f) - \mathfrak{e}_\tau(f) =&\, \lambda_0\left[\mathfrak{m}_\tau(\mm_\tau f) - \mathfrak{m}_\tau(f)\right] + \ip{\xi_\tau^\res D_\tau K_\tau f, D_\tau K_\tau f} \notag \\
        &+ 2\real\,b_\tau\left(D_\tau \xi_\tau D_\tau K_\tau f, e^{i\tau\lap}D_\tau K_\tau f\right) + b_\tau\left(D_\tau \xi_\tau D_\tau K_\tau f, D_\tau \xi_\tau D_\tau K_\tau f\right).
    \end{align}
    The last three terms satisfy
    \begin{align*}
        &\abs{\ip{\xi_\tau^\res D_\tau K_\tau f, D_\tau K_\tau f}} \lesssim \tau \omega_\tau^\gamma \norm{f}_{H^1}^2, \\  
        &\abs{b_\tau\left(D_\tau \xi_\tau D_\tau K_\tau f, e^{i\tau\lap}D_\tau K_\tau f\right)} \lesssim \tau^{\frac{3-\alpha}{2}}\omega_\tau^{\gamma+1} \norm{f}_{H^1}^2, \\
        &\abs{b_\tau\left(D_\tau \xi_\tau D_\tau K_\tau f, D_\tau \xi_\tau D_\tau K_\tau f\right)} \lesssim \tau^{2-\alpha} \omega_\tau^{\gamma} \norm{f}_{H^1}^2.
    \end{align*}
    The first bound follows as in the proof of \eqref{eq:proof_prop_stability_1} from \eqref{eq:D_K_f_est_2}. The second bound follows from \eqref{eq:lem_bt_est_1}, \eqref{eq:proof_prop_stability_1}, \eqref{eq:D_K_f_est_1} and \eqref{eq:D_K_f_est_2}, and the third from \eqref{eq:lem_bt_est_1}, \eqref{eq:proof_prop_stability_1} and \eqref{eq:D_K_f_est_2}. Substituting these bounds and \eqref{eq:proof_prop_stability_9} into \eqref{eq:proof_prop_stability_8} yields
    \begin{equation*}
        \abs{\mathfrak{e}_\tau(\mm_\tau f) - \mathfrak{e}_\tau(f)} \lesssim \tau \omega_\tau^\gamma \norm{f}_{H^1}^2,
    \end{equation*}
    which, together with Proposition~\ref{prop:equiv_m_e_norms}, proves the estimate for $\mathfrak{e}_\tau$ in \eqref{eq:prop_stability}.
\end{proof}

\begin{corollary}\label{cor:accum_stability}
    Let $\xi$ satisfy Assumptions~\ref{assump1} and~\ref{assump2}. There exists a constant $C>0$ such that for all sufficiently small $\tau>0$ and $\kappa\in\{0,1\}$,
    \begin{equation}\label{eq:cor_stability}
        \norm{\mm_\tau^n f}_{H^\kappa} \lesssim e^{C t_n\omega_\tau^\gamma} \norm{f}_{H^\kappa}, \qquad
        \norm{M_\tau^n \Pi_\tau f}_{H^\kappa} \lesssim e^{C t_n\omega_\tau^\gamma} \norm{f}_{H^\kappa},\qquad 
        0\leq n\leq T/\tau.
    \end{equation}
    Moreover, for any $\varepsilon>0$, we have $e^{CT\omega_\tau^\gamma}\leq\tau^{-\varepsilon}$ for all sufficiently small $\tau$.
\end{corollary}
\begin{proof}
    Let $C$ be the constant in Proposition~\ref{prop:one_step_stability}. Since $(1+C\tau\omega_\tau^\gamma)^n\leq e^{Ct_n\omega_\tau^\gamma}$, Propositions~\ref{prop:equiv_m_e_norms} and~\ref{prop:one_step_stability} give
    \begin{equation*}
        \norm{\mm_\tau^n f}_{L^2}^2 \lesssim \mathfrak{m}_\tau(\mm_\tau^n f) \leq e^{Ct_n\omega_\tau^\gamma}\mathfrak{m}_\tau(f) \lesssim e^{Ct_n\omega_\tau^\gamma}\norm{f}_{L^2}^2,
    \end{equation*}
    and the same argument with $\mathfrak{e}_\tau$ in place of $\mathfrak{m}_\tau$ gives the $H^1$-norm estimate. This proves the first estimate in \eqref{eq:cor_stability}, and the second one then follows from \eqref{eq:M_Pi_eq_Y_M_Y} and the uniform boundedness of $Y_\tau$ on $H^\kappa$. Finally, since $0<\gamma<1$, we have $CT\omega_\tau^\gamma\leq\varepsilon|\log\tau|$, i.e., $e^{CT\omega_\tau^\gamma}\leq\tau^{-\varepsilon}$, for all sufficiently small $\tau$.
\end{proof}

\subsection{Error estimates of the time discretization}\label{subsec:linear_error}

The main result of this subsection is the following estimate of the time discretization error.

\begin{proposition}\label{prop:time_discret}
    Let $\xi$ satisfy Assumptions~\ref{assump1} and~\ref{assump2}, and let $1<\sigma<2-\alpha$. For all sufficiently small $\tau$, we have for all $0\leq n\leq T/\tau$,
    \begin{align} \label{eq:prop_time_discret_1}
        \norm{\left(M_\tau^n-e^{-it_n H_\tau}\right)\Pi_\tau f}_{L^2} \lesssim \tau^{\frac{\sigma-\alpha}{2}^-} \norm{f}_{H^\sigma}, \qquad
        \norm{\left(M_\tau^n-e^{-it_n H_\tau}\right)\Pi_\tau f}_{H^1} \lesssim \tau^{\frac{\sigma-1}{2}^-} \norm{f}_{H^\sigma}.
    \end{align}
\end{proposition}

The $L^2$-norm estimate in \eqref{eq:prop_time_discret_1} follows from a direct bound of the one-step defect, while the $H^1$-norm estimate requires a discrete normal form. Throughout this subsection, $\xi$ and $\sigma$ are as in Proposition~\ref{prop:time_discret}. By \eqref{eq:M_Pi_eq_Y_M_Y} and \eqref{eq:eHt_Pi_eq_Y_eKt_Y}, we have
\begin{equation}\label{eq:self_adjoint_analog_time_discret}
    \left(M_\tau^n - e^{-it_n H_\tau}\right)\Pi_\tau = Y_\tau \left(\mathcal{M}_\tau^n - e^{-it_n K_\tau}\right) Y_\tau.
\end{equation}
It therefore suffices to estimate $\mm_\tau^n-e^{-it_nK_\tau}$, for which we use the telescoping identity
\begin{equation}\label{eq:tele_decomp_time_discret}
    \mathcal{M}_\tau^n - e^{-it_n K_\tau} = \sum_{j=0}^{n-1} \mathcal{M}_\tau^{n-1-j} \left(\mathcal{M}_\tau - e^{-i\tau K_\tau}\right) e^{-it_j K_\tau}.
\end{equation}
Let $P_{\tau/4}$ be the projection onto the frequencies $|k|\leq 2\tau^{-1/2}$ as in Section~\ref{subsec:shifted_norms}. Since $Y_\tau=Y_\tau P_{\tau/4}=P_{\tau/4}Y_\tau$, we have that $K_\tau$ commutes with $P_{\tau/4}$, and so does $e^{-itK_\tau}$, i.e.,
\begin{equation}\label{eq:P_commute_eitK}
    e^{-itK_\tau}P_{\tau/4} = P_{\tau/4}e^{-itK_\tau}, \qquad t\in\mathbb{R}.
\end{equation}
Moreover, we will repeatedly use the inverse inequality
\begin{equation}\label{eq:inverse_ineq}
    \norm{P_{\tau/4}g}_{H^{s}} \lesssim \tau^{-\frac{s-r}{2}} \norm{P_{\tau/4}g}_{H^{r}}, \qquad s\geq r.
\end{equation}

We start with an integral representation of the one-step defect $\mm_\tau-e^{-i\tau K_\tau}$. We have the identities
\begin{equation*}
    \mm_\tau = I + D_\tau K_\tau = I - i\int_0^\tau e^{ir\lap}K_\tau \diff r, \qquad
    e^{-i\tau K_\tau} = I - i\int_0^\tau e^{-ir K_\tau} K_\tau \diff r.
\end{equation*}
Subtracting them gives
\begin{equation*}
    \mathcal{M}_\tau - e^{-i\tau K_\tau} = i\int_0^\tau \left(e^{-irK_\tau} - e^{ir\lap}\right) K_\tau \diff r.
\end{equation*}
Inserting the Duhamel formula
\begin{equation}\label{eq:eitK_Duhamel_formula}
    e^{-irK_\tau} - e^{ir\lap} = -i\int_0^r e^{i(r-v)\lap} \xi_\tau e^{-iv K_\tau} \diff v,
\end{equation}
we obtain the integral representation
\begin{equation}\label{eq:one_step_defect_integral_form}
    \mathcal{M}_\tau - e^{-i\tau K_\tau} = \int_0^\tau \int_0^r e^{i(r-v)\lap} \xi_\tau e^{-iv K_\tau} K_\tau \diff v \diff r.
\end{equation}
We first collect two bounds of $K_\tau$ on the range of $P_{\tau/4}$.

\begin{lemma}\label{lem:K_P_f_est}
    We have
    \begin{equation}\label{eq:K_P_f_est}
        \norm{K_\tau P_{\tau/4} f}_{L^2} \lesssim \tau^{\frac{\sigma}{2}-1}\norm{f}_{H^\sigma}, \qquad
        \norm{K_\tau P_{\tau/4} f}_{H^{-1}} \lesssim \norm{f}_{H^\sigma}.
    \end{equation}
\end{lemma}
\begin{proof}
    By \eqref{eq:inverse_ineq}, we have
    \begin{equation*}
        \norm{\lap P_{\tau/4}f}_{L^2}\lesssim\tau^{\frac{\sigma}{2}-1}\norm{f}_{H^\sigma}.
    \end{equation*}
    Together with \eqref{eq:xi_fourier_est}, this gives
    \begin{equation*}
    \begin{aligned}
        \norm{K_\tau P_{\tau/4} f}_{L^2} &\lesssim \norm{\lap P_{\tau/4}f}_{L^2} + \norm{\xi_\tau P_{\tau/4} f}_{L^2} \\
        &\lesssim \tau^{\frac{\sigma}{2}-1}\norm{f}_{H^\sigma} + \tau^{-\frac{\alpha}{2}}\norm{f}_{L^2} \lesssim \tau^{\frac{\sigma}{2}-1}\norm{f}_{H^\sigma}.
    \end{aligned}
    \end{equation*}
    The second estimate in \eqref{eq:K_P_f_est} follows from $\|\lap P_{\tau/4}f\|_{H^{-1}}\lesssim\|f\|_{H^1}$ and $\|\xi_\tau g\|_{H^{-1}} \lesssim \|\xi\|_{H^{-1}} \|g\|_{H^1}$.
\end{proof}

\begin{lemma}\label{lem:one_step_L2}
    We have
    \begin{equation*}
        \norm{\left(\mathcal{M}_\tau - e^{-i\tau K_\tau}\right)P_{\tau/4}f}_{L^2} \lesssim \tau^{1+\frac{\sigma-\alpha}{2}} \norm{f}_{H^\sigma}.
    \end{equation*}
\end{lemma}
\begin{proof}
    By \eqref{eq:one_step_defect_integral_form}, \eqref{eq:xi_fourier_est}, Lemma~\ref{lem:boundedness} and \eqref{eq:K_P_f_est}, we have
    \begin{align*}
        \norm{\left(\mm_\tau - e^{-i\tau K_\tau}\right)P_{\tau/4} f}_{L^2} &\lesssim \int_0^\tau \int_0^r \norm{\xi_\tau e^{-ivK_\tau}K_\tau P_{\tau/4}f}_{L^2} \diff v \diff r \\
        &\lesssim \tau^{2-\frac{\alpha}{2}} \norm{K_\tau P_{\tau/4} f}_{L^2} \lesssim \tau^{1+\frac{\sigma-\alpha}{2}}\norm{f}_{H^\sigma},
    \end{align*}
    which completes the proof.
\end{proof}

\begin{proof}[Proof of the $L^2$-norm estimate in \eqref{eq:prop_time_discret_1}]
    For any small $\varepsilon>0$, by \eqref{eq:self_adjoint_analog_time_discret}, \eqref{eq:tele_decomp_time_discret} and Corollary~\ref{cor:accum_stability}, we have for sufficiently small $\tau$ and $0\leq n\leq T/\tau$,
    \begin{align*}
        \norm{\left(M_\tau^n-e^{-it_n H_\tau}\right)\Pi_\tau f}_{L^2} &\lesssim \sum_{j=0}^{n-1} \norm{\mm_\tau^{n-1-j}\left(\mm_\tau-e^{-i\tau K_\tau}\right) e^{-it_jK_\tau}Y_\tau f}_{L^2} \\
        &\lesssim \sum_{j=0}^{n-1} \tau^{-\varepsilon} \norm{\left(\mm_\tau-e^{-i\tau K_\tau}\right) e^{-it_jK_\tau}Y_\tau f}_{L^2} \\
        &\lesssim \sum_{j=0}^{n-1} \tau^{-\varepsilon} \tau^{1+(\sigma-\alpha)/2} \norm{e^{-it_jK_\tau}Y_\tau f}_{H^\sigma} 
        \lesssim \tau^{\frac{\sigma-\alpha}{2}-\varepsilon} \norm{f}_{H^\sigma}.
    \end{align*}
    Here, in the third step we applied Lemma~\ref{lem:one_step_L2} to $e^{-it_jK_\tau}Y_\tau f=P_{\tau/4}e^{-it_jK_\tau}Y_\tau f$, which holds by \eqref{eq:P_commute_eitK} and $Y_\tau=P_{\tau/4}Y_\tau$, and in the last step we used Lemma~\ref{lem:boundedness}. This proves the $L^2$-norm estimate in \eqref{eq:prop_time_discret_1}.
\end{proof}

We now turn to the $H^1$-norm estimate in \eqref{eq:prop_time_discret_1}, for which the above argument is not sufficient: applying the inverse inequality \eqref{eq:inverse_ineq} to Lemma~\ref{lem:one_step_L2} would cost an additional factor $\tau^{-1/2}$ and reduce the convergence order. Instead, we exploit the oscillatory cancellation in the accumulated error. To this end, we construct a normal form corrector $X_\tau$ by solving a discrete homological equation \cite{FaouGrebertPaturel2010}. This allows us to rewrite the leading non-resonant part of the one-step defect in a form that telescopes upon summation, so that the desired convergence order is retained.

Based on \eqref{eq:one_step_defect_integral_form}, we split the one-step defect into a principal part and a remainder,
\begin{equation}\label{eq:one_step_defect_split}
    \mm_\tau - e^{-i\tau K_\tau} = \Lambda_\tau K_\tau + R_\tau,
\end{equation}
where
\begin{align*}
    \Lambda_\tau &:= \int_0^\tau \int_0^r e^{i(r-v)\lap} \xi_\tau e^{iv\lap}\, \diff v\, \diff r, \\
    R_\tau &:= \int_0^\tau \int_0^r e^{i(r-v)\lap} \xi_\tau \left( e^{-iv K_\tau} - e^{iv\lap} \right) K_\tau\, \diff v\, \diff r.
\end{align*}
By the definition of $\Lambda_\tau$ and \eqref{eq:xi_fourier_est}, we have
\begin{equation}\label{eq:Lambda_entry_est}
    \abs{(\Lambda_\tau)_{k,\ell}} = \abs{\int_0^\tau \int_0^r e^{-i(r-v)k^2} (\xi_\tau)_{k,\ell} e^{-iv\ell^2} \, \diff v \, \diff r} \lesssim \tau^2\omega_\tau^\gamma.
\end{equation}
We denote by $\Lambda_\tau^\res$ the resonant part of $\Lambda_\tau$, with Fourier matrix entries
\begin{equation*}
    \left(\Lambda_\tau^\res\right)_{k,\ell} = \begin{cases}
        (\Lambda_\tau)_{k,\ell}, & k^2 = \ell^2, \\
        0, & k^2 \neq \ell^2,
    \end{cases}
\end{equation*}
and define the corrector $X_\tau$ by its Fourier matrix entries
\begin{equation*}
    (X_\tau)_{k,\ell} = \begin{cases}
        -\frac{(\Lambda_\tau)_{k,\ell}}{e^{-i\tau k^2}-e^{-i\tau \ell^2}}, & k^2\neq \ell^2, \\
        0, & k^2 = \ell^2.
    \end{cases}
\end{equation*}
By construction, $X_\tau$ solves the discrete homological equation
\begin{equation*}
    X_\tau e^{i\tau\lap} - e^{i\tau\lap} X_\tau = \Lambda_\tau - \Lambda_\tau^\res.
\end{equation*}
Using \eqref{eq:one_step_defect_split}, we can therefore rewrite the one-step defect exactly as
\begin{equation}\label{eq:local_defect_leading_eq}
    \mm_\tau - e^{-i\tau K_\tau} = \left(X_\tau K_\tau e^{-i\tau K_\tau} - \mm_\tau X_\tau K_\tau\right) + \mathscr{R}_\tau,
\end{equation}
where the remainder $\mathscr{R}_\tau$ is defined by
\begin{equation}\label{eq:remainder_in_accum}
    \mathscr{R}_\tau = \Lambda_\tau^\res K_\tau + R_\tau + \left(\mm_\tau-e^{i\tau\lap}\right)X_\tau K_\tau - X_\tau \left(e^{-i\tau K_\tau} - e^{i\tau\lap}\right) K_\tau.
\end{equation}
Substituting \eqref{eq:local_defect_leading_eq} into the telescoping sum \eqref{eq:tele_decomp_time_discret}, we obtain
\begin{equation}\label{eq:time_discret_normal_form_decomp}
    \mm_\tau^n - e^{-it_n K_\tau} = \left(X_\tau K_\tau e^{-it_n K_\tau} - \mm_\tau^n X_\tau K_\tau\right) + \sum_{j=0}^{n-1} \mm_\tau^{n-1-j} \mathscr{R}_\tau e^{-it_jK_\tau}.
\end{equation}
It remains to estimate the corrector $X_\tau$ and the remainder $\mathscr{R}_\tau$.

\begin{lemma}\label{lem:X_tau_est}
    We have
    \begin{equation}\label{eq:X_tau_est}
        \norm{X_\tau f}_{L^2} \lesssim \tau\omega_\tau^{\gamma+1}\norm{f}_{H^{-1}}, \qquad
        \norm{X_\tau f}_{H^1} \lesssim \tau\omega_\tau^{\gamma+1}\norm{f}_{L^2}.
    \end{equation}
\end{lemma}
\begin{proof}
    As in \eqref{eq:pt_est}, the definition of $X_\tau$ and \eqref{eq:Lambda_entry_est} give
    \begin{equation*}
        \abs{(X_\tau)_{k,\ell}} \lesssim \frac{\tau \omega_\tau^\gamma}{\abs{k^2-\ell^2}} \qquad \text{for} \qquad k^2\neq \ell^2.
    \end{equation*}
    Hence, using Lemma~\ref{lem:sum_bounds} and the Cauchy--Schwarz inequality, we obtain
    \begin{align*}
        \norm{X_\tau f}_{L^2}^2 &= 2\pi\sum_{k} \abs{\sum_{\ell} \left[(X_\tau)_{k,\ell}\ip{\ell}\right] \ip{\ell}^{-1}\widehat{f}(\ell)}^2 \\
        &\leq 2\pi\sum_{k} \left( \sum_{\ell} \abs{(X_\tau)_{k,\ell}}\ip{\ell} \right) \left(\sum_{\ell} \abs{(X_\tau)_{k,\ell}}\ip{\ell} \ip{\ell}^{-2}\abs{\widehat{f}(\ell)}^2 \right) \\
        &\lesssim \tau \omega_\tau^{\gamma+1} \sum_{\ell} \ip{\ell}^{-2}\abs{\widehat{f}(\ell)}^2 \left( \sum_{k} \abs{(X_\tau)_{k,\ell}}\ip{\ell} \right) 
        \lesssim \tau^2 \omega_\tau^{2(\gamma+1)} \norm{f}_{H^{-1}}^2,
    \end{align*}
    which proves the first estimate in \eqref{eq:X_tau_est}. Similarly,
    \begin{align*}
        \norm{X_\tau f}_{H^1}^2 &= 2\pi\sum_{k} \abs{\sum_{\ell} \ip{k}(X_\tau)_{k,\ell}\widehat{f}(\ell)}^2 \\
        &\leq 2\pi\sum_k \left(\sum_\ell \ip{k}\abs{(X_\tau)_{k,\ell}}\right) \left(\sum_\ell \ip{k}\abs{(X_\tau)_{k,\ell}} \abs{\widehat{f}(\ell)}^2\right) \\
        &\lesssim \tau \omega_\tau^{\gamma+1} \sum_\ell \abs{\widehat{f}(\ell)}^2 \sum_k \ip{k}\abs{(X_\tau)_{k,\ell}} 
        \lesssim \tau^2 \omega_\tau^{2(\gamma+1)} \norm{f}_{L^2}^2,
    \end{align*}
    which completes the proof.
\end{proof}

\begin{lemma}\label{lem:remainder_est}
    The four terms of the remainder \eqref{eq:remainder_in_accum} satisfy
    \begin{align}\label{eq:RR_est_1}
        &\norm{\Lambda_\tau^\res K_\tau P_{\tau/4} f}_{H^1} \lesssim \tau^{\frac{\sigma+1}{2}}\omega_\tau^\gamma \norm{f}_{H^\sigma}, \qquad
        \norm{R_\tau P_{\tau/4} f}_{H^1} \lesssim \tau^{\frac{\sigma+3}{2}-\alpha} \norm{f}_{H^\sigma}, \\
        \label{eq:RR_est_3}
        &\norm{\left(\mm_\tau-e^{i\tau\lap}\right)X_\tau K_\tau P_{\tau/4} f}_{H^1} \lesssim \tau^{\frac{3-\alpha}{2}}\omega_\tau^{\gamma+1} \norm{f}_{H^\sigma}, \\
        \label{eq:RR_est_4}
        &\norm{X_\tau\left(e^{-i\tau K_\tau}-e^{i\tau\lap}\right)K_\tau P_{\tau/4} f}_{H^1} \lesssim \tau^{1+\frac{\sigma-\alpha}{2}}\omega_\tau^{\gamma+1} \norm{f}_{H^\sigma}.
    \end{align}
\end{lemma}
\begin{proof}
    Since $\xi_\tau=P_{\tau/4}\xi_\tau$, the operators $\Lambda_\tau^\res$, $R_\tau$ and $\mm_\tau-e^{i\tau\lap}=D_\tau\xi_\tau$ map into the range of $P_{\tau/4}$. Hence, by \eqref{eq:inverse_ineq} with $s=1$ and $r=0$, the bounds \eqref{eq:RR_est_1}--\eqref{eq:RR_est_3} follow from the corresponding $L^2$-norm bounds with an additional factor $\tau^{-1/2}$.
    By the definition of $\Lambda_\tau^\res$, \eqref{eq:Lambda_entry_est} and \eqref{eq:K_P_f_est} give
    \begin{equation*}
        \norm{\Lambda_\tau^\res K_\tau P_{\tau/4} f}_{L^2} \lesssim \tau^2\omega_\tau^\gamma \norm{K_\tau P_{\tau/4} f}_{L^2} \lesssim \tau^{1+\frac{\sigma}{2}}\omega_\tau^\gamma \norm{f}_{H^\sigma},
    \end{equation*}
    which proves the first estimate in \eqref{eq:RR_est_1}. Similarly, by \eqref{eq:eitK_Duhamel_formula}, \eqref{eq:xi_fourier_est} and \eqref{eq:K_P_f_est}, we have
    \begin{align*}
        \norm{R_\tau P_{\tau/4} f}_{L^2} &\lesssim \tau^{-\frac{\alpha}{2}} \int_0^\tau \int_0^r \int_0^v \norm{e^{i(v-h)\lap} \xi_\tau e^{-ihK_\tau} K_\tau P_{\tau/4} f}_{L^2} \, \diff h\, \diff v\, \diff r \\
        &\lesssim \tau^{2+\frac{\sigma}{2}-\alpha} \norm{f}_{H^\sigma},
    \end{align*}
    which proves the second estimate in \eqref{eq:RR_est_1}. To prove \eqref{eq:RR_est_3}, we use \eqref{eq:xi_fourier_est}, \eqref{eq:X_tau_est} and \eqref{eq:K_P_f_est} to get
    \begin{align*}
        &\norm{\left(\mm_\tau-e^{i\tau\lap}\right)X_\tau K_\tau P_{\tau/4} f}_{L^2} \\
        &\ \lesssim \tau^{1-\frac{\alpha}{2}} \norm{X_\tau K_\tau P_{\tau/4} f}_{L^2} \lesssim \tau^{2-\frac{\alpha}{2}}\omega_\tau^{\gamma+1} \norm{K_\tau P_{\tau/4} f}_{H^{-1}} 
        \lesssim \tau^{2-\frac{\alpha}{2}}\omega_\tau^{\gamma+1} \norm{f}_{H^\sigma},
    \end{align*}
    which proves \eqref{eq:RR_est_3}. For \eqref{eq:RR_est_4}, by \eqref{eq:eitK_Duhamel_formula}, \eqref{eq:xi_fourier_est} and Lemma~\ref{lem:boundedness}, we have
    \begin{equation*}
        \norm{\left(e^{-i\tau K_\tau}-e^{i\tau\lap}\right) f}_{L^2} \leq \int_0^\tau \norm{e^{i(\tau-r)\lap}\xi_\tau e^{-ir K_\tau}f}_{L^2} \diff r \lesssim \tau^{1-\frac{\alpha}{2}} \norm{f}_{L^2}.
    \end{equation*}
    Combining this with \eqref{eq:X_tau_est} and \eqref{eq:K_P_f_est} proves \eqref{eq:RR_est_4}.
\end{proof}

\begin{proof}[Proof of the $H^1$-norm estimate in \eqref{eq:prop_time_discret_1}]
    By \eqref{eq:P_commute_eitK}, we have $e^{-it_jK_\tau}P_{\tau/4}f=P_{\tau/4}e^{-it_jK_\tau}f$. Hence Lemma~\ref{lem:remainder_est} applied to $e^{-it_jK_\tau}f$, together with Lemma~\ref{lem:boundedness} and Corollary~\ref{cor:accum_stability}, shows that the accumulated remainder satisfies
    \begin{equation}\label{eq:accum_reminder_est}
        \norm{\sum_{j=0}^{n-1} \mm_\tau^{n-1-j} \mathscr{R}_\tau e^{-it_jK_\tau}P_{\tau/4} f}_{H^1} \lesssim n e^{CT\omega_\tau^{\gamma}} \tau^{\frac{\sigma+1}{2}}\omega_\tau^{\gamma} \norm{f}_{H^\sigma} \lesssim e^{CT\omega_\tau^{\gamma}} \tau^{\frac{\sigma-1}{2}}\omega_\tau^{\gamma} \norm{f}_{H^\sigma}.
    \end{equation}
    For the leading term, \eqref{eq:X_tau_est}, \eqref{eq:K_P_f_est} and Corollary~\ref{cor:accum_stability} give
    \begin{equation}\label{eq:leading_est}
        \norm{\left(X_\tau K_\tau e^{-it_n K_\tau} - \mm_\tau^n X_\tau K_\tau\right)P_{\tau/4} f}_{H^1} \lesssim e^{CT \omega_\tau^{\gamma}} \tau^{\frac{\sigma}{2}} \omega_\tau^{\gamma+1} \norm{f}_{H^\sigma}.
    \end{equation}
    For any $\varepsilon>0$, the factors $e^{CT\omega_\tau^\gamma}$ and $\omega_\tau^{\gamma+1}$ are bounded by $C_\varepsilon\tau^{-\varepsilon}$ for sufficiently small $\tau$. Hence, inserting \eqref{eq:accum_reminder_est} and \eqref{eq:leading_est} into \eqref{eq:time_discret_normal_form_decomp}, applied to $Y_\tau f=P_{\tau/4}Y_\tau f$, we obtain
    \begin{equation*}
        \norm{Y_\tau\left(\mathcal{M}_\tau^n - e^{-it_n K_\tau}\right) Y_\tau f}_{H^1} \lesssim \tau^{\frac{\sigma-1}{2}-\varepsilon} \norm{f}_{H^\sigma},
    \end{equation*}
    which, together with \eqref{eq:self_adjoint_analog_time_discret}, proves the $H^1$-norm estimate in \eqref{eq:prop_time_discret_1}.
\end{proof}


\section{Error estimates of the EWI}\label{sec:full_est}

In this section, we estimate each term in the error equation \eqref{eq:error_equation} and complete the proof of Theorem~\ref{thm:main}.
Throughout this section, we fix $1<\sigma<2-\alpha$. Since $\psi_0\in H^{2-\alpha}\subset H^\sigma$, the discussion in Section~\ref{subsec:main_results} gives $\psi\in L^\infty([0,T];H^\sigma)$. Moreover, $\varepsilon>0$ denotes a small parameter, $\kappa\in\{0,1\}$, and
\begin{equation*}
    p_0 = \frac{\sigma-\alpha}{2}, \qquad p_1 = \frac{\sigma-1}{2}.
\end{equation*}
All estimates below hold for $0<\tau<\tau_0$, where $\tau_0$ may depend on $\varepsilon$.

\subsection{Estimates of the error terms}

We first need the following estimates.
\begin{lemma}\label{lem:time_reg}
    For all $0\leq t\leq T$, we have
    \begin{align}
        \label{eq:time_reg_est}
        &\norm{\left(e^{it\lap}-I\right)f}_{H^\kappa} + \norm{\left(e^{-itH}-I\right)f}_{H^\kappa} \lesssim t^{\frac{\sigma-\kappa}{2}} \norm{f}_{H^\sigma}, \\
        \label{eq:D_itI_est}
        &\norm{(D_\tau+i\tau I)f}_{H^\kappa} \lesssim \tau^{1+\frac{\sigma-\kappa}{2}} \norm{f}_{H^\sigma}.
    \end{align}
\end{lemma}
\begin{proof}
    Let $G\in\{-\lap, H\}$. Since $e^{-itG}-I = -i\int_0^t e^{-ivG}G \diff v$, Lemma~\ref{lem:boundedness} with $s=\sigma-2$ and the first estimate in \eqref{eq:elliptic_est} give
    \begin{equation*}
        \norm{\left(e^{-itG}-I\right)f}_{H^{\sigma-2}} \leq \int_0^t \norm{e^{-ivG}Gf}_{H^{\sigma-2}} \diff v \lesssim t\norm{Gf}_{H^{\sigma-2}} \lesssim t \norm{f}_{H^\sigma},
    \end{equation*}
    where $|\sigma-2|<2-\alpha$ since $\sigma>\alpha$. Moreover, Lemma~\ref{lem:boundedness} gives
    \begin{equation*}
        \norm{(e^{-itG}-I)f}_{H^\sigma}\lesssim\norm{f}_{H^\sigma}.
    \end{equation*}
    Interpolating between $H^{\sigma-2}$ and $H^\sigma$, we obtain
    \begin{equation*}
        \norm{\left(e^{-itG}-I\right)f}_{H^\kappa} \leq \norm{\left(e^{-itG}-I\right)f}_{H^{\sigma-2}}^{\frac{\sigma-\kappa}{2}} \norm{\left(e^{-itG}-I\right)f}_{H^\sigma}^{1-\frac{\sigma-\kappa}{2}} \lesssim t^{\frac{\sigma-\kappa}{2}} \norm{f}_{H^\sigma},
    \end{equation*}
    which proves \eqref{eq:time_reg_est}. Finally, by the definition of $D_\tau$,
    \begin{equation*}
        D_\tau + i\tau I = -i\int_0^\tau \left(e^{ir\lap}-I\right) \diff r,
    \end{equation*}
    and \eqref{eq:D_itI_est} follows from \eqref{eq:time_reg_est}.
\end{proof}

We now estimate the terms $\mathcal{E}_0^n,\ldots,\mathcal{E}_3^n$ in \eqref{eq:error_equation}.
\begin{proposition}\label{prop:all_terms_est}
    Let $\sigma$ be fixed as above and $\kappa\in\{0,1\}$. For sufficiently small $\tau$ and $0\leq n \leq T/\tau$, we have
    \begin{equation*}
        \norm{\mathcal{E}_0^n}_{H^\kappa} \lesssim \tau^{p_\kappa-\varepsilon}, \qquad
        \norm{\mathcal{E}_1^n}_{H^\kappa} \lesssim \tau^{p_\kappa-\varepsilon}, \qquad
        \norm{\mathcal{E}_2^n}_{H^\kappa} \lesssim \tau^{\frac{\sigma-\kappa}{2}-\varepsilon}, \qquad
        \norm{\mathcal{E}_3^n}_{H^\kappa} \lesssim \tau^{\frac{\sigma-\kappa}{2}}.
    \end{equation*}
\end{proposition}
\begin{proof}
    By \eqref{eq:prop_decomp} and Propositions~\ref{prop:filt_comp} and~\ref{prop:time_discret}, we have
    \begin{equation*}
        \norm{\mathcal{E}_0^n}_{H^\kappa} \lesssim \tau^{p_\kappa-\varepsilon} \norm{\psi_0}_{H^\sigma} \lesssim \tau^{p_\kappa-\varepsilon}.
    \end{equation*}
    Since $\psi\in L^\infty([0,T];H^\sigma)$ and $H^\sigma$ is an algebra, the same argument gives
    \begin{equation*}
        \norm{\mathcal{E}_1^n}_{H^\kappa} \lesssim \tau^{p_\kappa-\varepsilon} \max_{0\leq j\leq n-1}\norm{F(\psi(t_j))}_{H^\sigma} \lesssim \tau^{p_\kappa-\varepsilon}.
    \end{equation*}
    By Corollary~\ref{cor:accum_stability} and \eqref{eq:D_itI_est}, we obtain
    \begin{equation*}
        \norm{\mathcal{E}_2^n}_{H^\kappa} \lesssim \tau^{\frac{\sigma-\kappa}{2}-\varepsilon} \max_{0\leq j\leq T/\tau}\norm{F(\psi(t_j))}_{H^\sigma} \lesssim \tau^{\frac{\sigma-\kappa}{2}-\varepsilon}.
    \end{equation*}
    For $\mathcal{E}_3^n$, we split, for $0\le j\le n-1$ and $0\leq r\leq\tau$,
    \begin{align}\label{eq:proof_E3_decomp}
        &e^{-i(\tau-r)H} F\left(\psi(t_j+r)\right) - F\left(\psi(t_j)\right) \notag \\
        &\ = e^{-i(\tau-r)H}\left[F\left(\psi(t_j+r)\right) - F\left(\psi(t_j)\right)\right] + \left(e^{-i(\tau-r)H}-I\right) F\left(\psi(t_j)\right).
    \end{align}
    By the Duhamel formula
    \begin{equation*}
        \psi(t_j+r) - \psi(t_j) = \left(e^{-irH}-I\right)\psi(t_j) - i \int_{t_j}^{t_j+r} e^{-i(t_j+r-v)H} F(\psi(v)) \diff v,
    \end{equation*}
    \eqref{eq:time_reg_est} and Lemma~\ref{lem:boundedness}, we have
    \begin{equation*}
        \norm{\psi(t_j+r) - \psi(t_j)}_{H^\kappa} \lesssim r^{\frac{\sigma-\kappa}{2}} \norm{\psi(t_j)}_{H^\sigma} + r \sup_{v\in[t_j,t_j+r]}\norm{F(\psi(v))}_{H^\kappa} \lesssim r^{\frac{\sigma-\kappa}{2}}.
    \end{equation*}
    Hence, by Lemma~\ref{lem:boundedness}, the algebra property of $H^1$ and the embedding $H^1 \hookrightarrow L^\infty$, the first term on the right-hand side of \eqref{eq:proof_E3_decomp} satisfies
    \begin{equation*}
        \norm{e^{-i(\tau-r)H}\left[F\left(\psi(t_j+r)\right) - F\left(\psi(t_j)\right)\right]}_{H^\kappa} \lesssim \norm{\psi(t_j+r)-\psi(t_j)}_{H^\kappa} \lesssim r^{\frac{\sigma-\kappa}{2}},
    \end{equation*}
    while \eqref{eq:time_reg_est} bounds the second term by $(\tau-r)^{(\sigma-\kappa)/2}\|F(\psi(t_j))\|_{H^\sigma}\lesssim (\tau-r)^{(\sigma-\kappa)/2}$. Combining these bounds with Lemma~\ref{lem:boundedness} yields
    \begin{equation*}
        \norm{\mathcal{E}_3^n}_{H^\kappa} \lesssim n\tau \max_{0\le j\le n-1}\sup_{0\le r\le \tau}\norm{e^{-i(\tau-r)H} F\left(\psi(t_j+r)\right) - F\left(\psi(t_j)\right)}_{H^\kappa} \lesssim \tau^{\frac{\sigma-\kappa}{2}}.
    \end{equation*}
    This completes the proof.
\end{proof}

\subsection{Proof of Theorem~\ref{thm:main}}

We prove Theorem~\ref{thm:main} by induction on $n$. We first bound $e^n$ under the assumption that, for some $1\leq n \leq T/\tau$,
\begin{equation*}
    \norm{e^j}_{H^1} \leq 1, \qquad \forall\, 0\le j\le n-1.
\end{equation*}
Let $M:=\sup_{0\leq t\leq T}\|\psi(t)\|_{H^1}$. Then for all $0\leq j\leq n-1$, we have
\begin{equation*}
    \norm{\psi^j}_{H^1} \leq \norm{e^j}_{H^1} + \norm{\psi(t_j)}_{H^1} \leq 1 + M.
\end{equation*}
Hence, by the algebra property of $H^1$ and the embedding $H^1\hookrightarrow L^\infty$, we have for $\kappa\in\{0,1\}$,
\begin{equation*}
    \norm{F\left(\psi^j\right) - F\left(\psi(t_j)\right)}_{H^\kappa} \leq C \left(\norm{\psi^j}_{H^1}^2 + \norm{\psi(t_j)}_{H^1}^2\right) \norm{e^j}_{H^\kappa} \leq C (1+M)^2 \norm{e^j}_{H^\kappa}.
\end{equation*}
Using $\|D_\tau f\|_{H^\kappa}\lesssim \tau\|f\|_{H^\kappa}$ and Corollary~\ref{cor:accum_stability}, we obtain
\begin{equation*}
    \norm{Z^n}_{H^\kappa} \leq C_1 \tau \sum_{j=0}^{n-1} e^{C_0(t_n-t_{j+1})\omega_\tau^\gamma} \norm{e^j}_{H^\kappa}.
\end{equation*}
Applying Proposition~\ref{prop:all_terms_est} to \eqref{eq:error_equation}, we then have for sufficiently small $\tau$,
\begin{equation*}
    \norm{e^n}_{H^\kappa} \leq C_\varepsilon \tau^{p_\kappa-\frac{\varepsilon}{2}} + C_1 \tau \sum_{j=0}^{n-1} e^{C_0(t_n-t_{j+1})\omega_\tau^\gamma} \norm{e^j}_{H^\kappa}.
\end{equation*}
Multiplying both sides by $e^{-C_0 t_n \omega_\tau^\gamma}\leq 1$ and using $e^{-C_0 t_{j+1} \omega_\tau^\gamma}\leq e^{-C_0 t_j \omega_\tau^\gamma}$, we obtain
\begin{equation*}
    e^{-C_0 t_n \omega_\tau^\gamma} \norm{e^n}_{H^\kappa} \leq C_\varepsilon \tau^{p_\kappa-\frac{\varepsilon}{2}} + C_1 \tau \sum_{j=0}^{n-1} e^{-C_0 t_j \omega_\tau^\gamma} \norm{e^j}_{H^\kappa}.
\end{equation*}
The discrete Gronwall inequality then gives, after multiplying back by the exponential factor,
\begin{equation*}
    \norm{e^n}_{H^\kappa} \leq C_\varepsilon \tau^{p_\kappa-\frac{\varepsilon}{2}} e^{C_0 t_n \omega_\tau^\gamma + C_1 t_n} \leq C_\varepsilon \tau^{p_\kappa-\frac{\varepsilon}{2}} e^{C_0 T \omega_\tau^\gamma + C_1 T}.
\end{equation*}
Absorbing $e^{C_1 T}$ into $C_\varepsilon$ and $e^{C_0 T \omega_\tau^\gamma}$ into $\tau^{-\varepsilon/2}$, we finally obtain
\begin{equation}\label{eq:induction_result}
    \norm{e^n}_{H^\kappa} \leq C_\varepsilon \tau^{p_\kappa-\varepsilon}.
\end{equation}

We now complete the induction. Since $\sigma>1$, we may assume $\varepsilon<p_1$, and we show that
\begin{equation}\label{eq:induction_H1}
    \norm{e^n}_{H^1} \leq 1, \qquad \forall\, 0\le n\le T/\tau.
\end{equation}
For $n=0$, we have $\|e^0\|_{H^1}=\|(\Pi_\tau-I)\psi_0\|_{H^1}\lesssim\tau^{p_1}\leq 1$ for sufficiently small $\tau$. If $\|e^j\|_{H^1}\leq 1$ for all $0\le j\le n-1$, then \eqref{eq:induction_result} with $\kappa=1$ gives $\|e^n\|_{H^1}\leq C_\varepsilon\tau^{p_1-\varepsilon}\leq 1$ for sufficiently small $\tau$, where the smallness condition on $\tau$ does not depend on $n$. This proves \eqref{eq:induction_H1} by induction. Consequently, \eqref{eq:induction_result} holds for all $1\le n\le T/\tau$, which, together with $\|e^0\|_{H^\kappa}=\|(\Pi_\tau-I)\psi_0\|_{H^\kappa}\lesssim\tau^{(\sigma-\kappa)/2}\leq\tau^{p_\kappa}$, gives
\begin{equation*}
    \norm{e^n}_{H^\kappa}\lesssim \tau^{p_\kappa-\varepsilon}, \qquad \forall\, 0\le n\le T/\tau,\ \kappa\in\{0,1\}.
\end{equation*}
In particular,
\begin{equation*}
    \norm{\psi^n}_{H^1} \leq \norm{e^n}_{H^1} + \norm{\psi(t_n)}_{H^1} \leq 1 + M.
\end{equation*}
Finally, since $\sigma\in(1,2-\alpha)$ is arbitrary, we may take $\sigma=2-\alpha-\delta$ with $0<\delta<1-\alpha$, which gives $p_0=1-\alpha-\delta/2$ and $p_1=(1-\alpha-\delta)/2$. Since $\delta$ and $\varepsilon$ can be chosen arbitrarily small, this proves Theorem~\ref{thm:main}.


\section{Numerical results}\label{sec:numerics}

In this section, we present numerical results that illustrate the error estimates in Theorem~\ref{thm:main} and Corollary~\ref{cor:main} for the filtered EWI \eqref{eq:scheme} applied to the NLSE \eqref{eq:nlse} with distributional potentials.

In all simulations, the computational domain is $[-\pi, \pi)$ with periodic boundary conditions, and the EWI \eqref{eq:scheme} is implemented with the Fourier spectral method in space. Unless stated otherwise, we take $\beta=-1$ in \eqref{eq:nlse}. We measure the errors by
\begin{equation*}
    e_{L^2} = \max_{0 \leq n \leq T/\tau} \norm{\psi^n-\psi(t_n)}_{L^2}, \qquad
    e_{H^1} = \max_{0 \leq n \leq T/\tau} \norm{\psi^n-\psi(t_n)}_{H^1}.
\end{equation*}

We test the convergence of the EWI \eqref{eq:scheme} for the following three types of distributional potentials:

\smallskip

(i) White noise: $\xi$ is a realization of the real spatial white noise defined in Section~\ref{subsec:main_results}, which, by Lemma~\ref{lem:white_noise}, satisfies
    \begin{equation*}
        \xi \in \mathcal{C}^{\left(-\frac{1}{2}\right)^-}, \qquad \abs{\widehat{\xi}(k)} \lesssim \left[\log(2+|k|)\right]^{\frac{1}{2}}, \quad \forall\, k \in \mathbb{Z}.
    \end{equation*}
    In practice, $\xi$ is generated by sampling its Fourier coefficients according to \eqref{eq:white_noise_fourier_coeff}.
    
(ii) Fractionally smoothed white noise: $\xi$ is a realization of a fractionally smoothed white noise, i.e.,
    \begin{equation}\label{eq:frac_smoothed_white_noise}
        \xi = \ip{\px}^{-\rho} \eta, \qquad \eta \text{ is a real spatial white noise and } 0<\rho\leq \frac{1}{2},
    \end{equation}
    which, by Lemma~\ref{lem:white_noise} and the smoothing property of $\langle\partial_x\rangle^{-\rho}$, satisfies
    \begin{equation*}
        \xi \in \mathcal{C}^{\left(-\frac{1}{2}+\rho\right)^-}, \qquad \abs{\widehat{\xi}(k)} \lesssim \ip{k}^{-\rho} \left[\log(2+|k|)\right]^{\frac{1}{2}}\leq \left[\log(2+|k|)\right]^{\frac{1}{2}}, \quad \forall\, k \in \mathbb{Z}.
    \end{equation*}
    
(iii) White noise plus an inverse power function: $\xi = \eta+V_q$, where $\eta$ is a realization of the real spatial white noise and
    \begin{equation}\label{eq:inverse_power_func}
        V_q(x) = |x|^{-q}, \qquad \frac{1}{2}<q<1.
    \end{equation}
    The function $V_q$ satisfies
    \begin{equation*}
        V_q \in \mathcal{C}^{-q}, \qquad V_q \in L^1.
    \end{equation*}
    In particular, $V_q\in L^1$ implies that the Fourier coefficients of $V_q$ are bounded, and hence
    \begin{equation*}
        \xi \in \mathcal{C}^{-q}, \qquad \abs{\widehat{\xi}(k)} \lesssim \left[\log(2+|k|)\right]^{\frac{1}{2}}, \quad \forall\, k \in \mathbb{Z}.
    \end{equation*}

\smallskip

\begin{figure}[htbp]
    \centering
    {\includegraphics[width=0.46\textwidth]{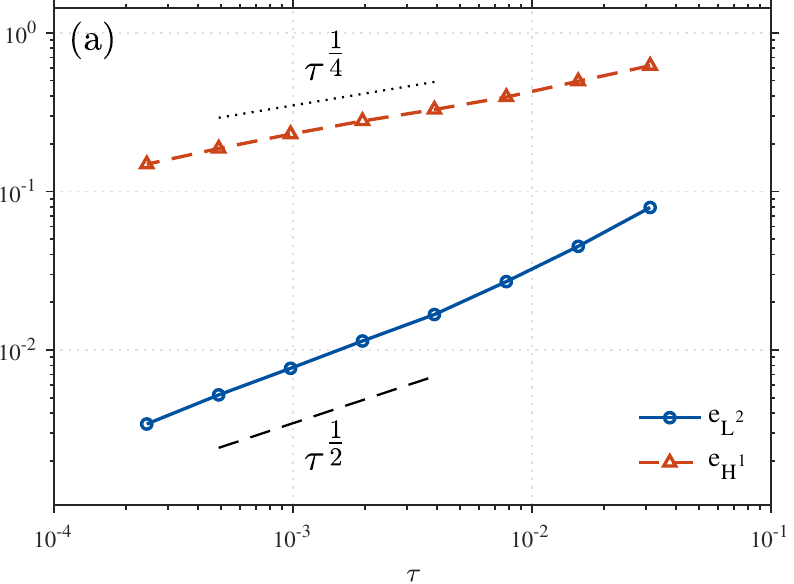}}
    \hfill
    {\includegraphics[width=0.46\textwidth]{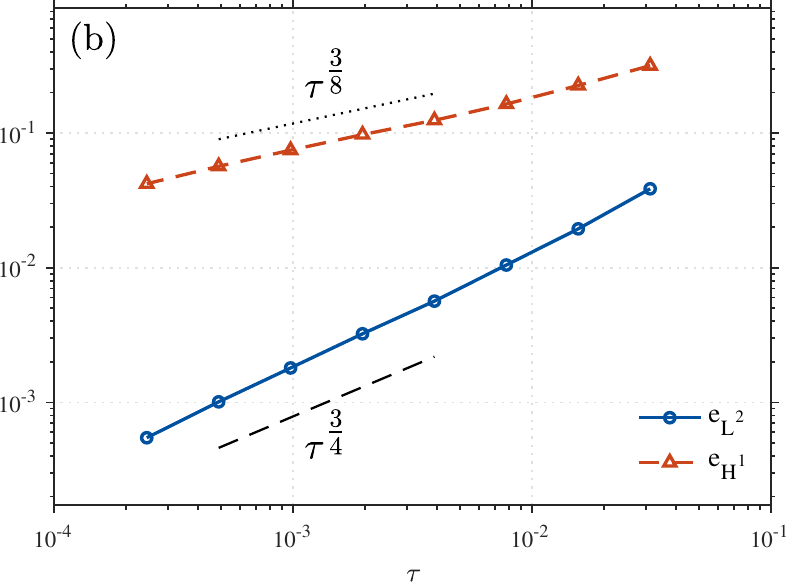}}
    \par
    {\includegraphics[width=0.46\textwidth]{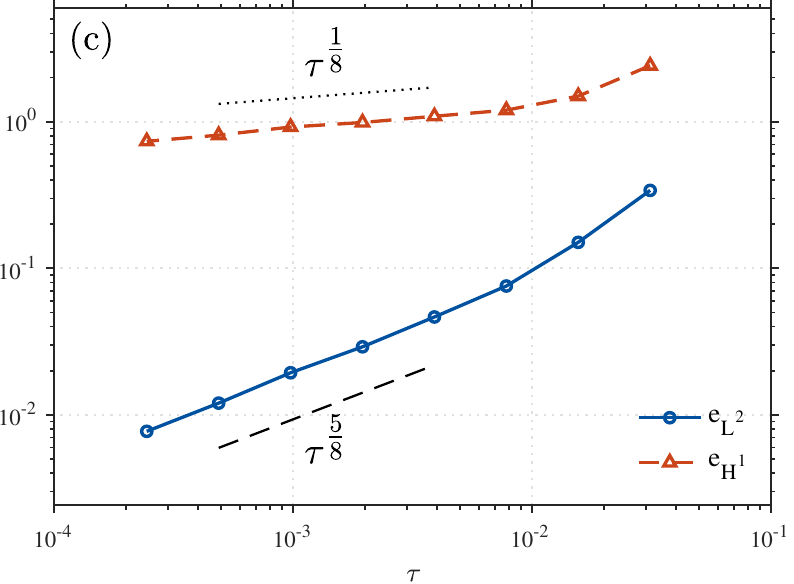}}
    \caption{$L^2$- and $H^1$-norm errors of the EWI \eqref{eq:scheme} for the NLSE with different potentials: (a) white noise, (b) fractionally smoothed white noise \eqref{eq:frac_smoothed_white_noise} with $\rho=1/4$, and (c) white noise plus the inverse power function \eqref{eq:inverse_power_func} with $q=3/4$.}
    \label{fig:convergence}
\end{figure}

To match the regularity assumption on the initial data in
Theorem~\ref{thm:main}, for each potential we take a random initial datum $\psi_0\in H^s(\mathbb{T})$ generated by
\begin{equation*}
    \widehat{\psi_0}(k) = \frac{1}{2} \ip{k}^{-(s+0.51)} z_k, \qquad k \in \mathbb{Z},
\end{equation*}
where $z_k$ are independent complex random variables whose real and imaginary parts are independent and uniformly distributed on $[-1,1]$. We take $s=3/2$, $s=3/2+\rho$ and $s=2-q$ for the potentials (i), (ii) and (iii), respectively, with the same realization of $\{z_k\}$. We fix the mesh size $h=\pi/2^{15}$ and the final time $T=1$, and compute the reference solution with $\tau_{\mathrm{ref}}=2^{-16}$.

Figure~\ref{fig:convergence} shows the $L^2$-norm and $H^1$-norm errors of the filtered EWI for these three potentials, with a fixed realization of the white noise. From this figure, we can draw the following conclusions:

(i) Figure~\ref{fig:convergence}(a) shows the errors for the white noise potential, which exhibit the convergence rates predicted by Corollary~\ref{cor:main}.

(ii) Figure~\ref{fig:convergence}(b) shows the errors for the fractionally smoothed white noise \eqref{eq:frac_smoothed_white_noise} with $\rho=1/4$. In this case, Theorem~\ref{thm:main} predicts the convergence orders $\frac{3}{4}^-$ and $\frac{3}{8}^-$ in $L^2$- and  $H^1$-norms, respectively,  which are confirmed by the numerical results.

(iii) Figure~\ref{fig:convergence}(c) shows the errors for the white noise plus the inverse power function \eqref{eq:inverse_power_func} with $q=3/4$, for which Theorem~\ref{thm:main} predicts the convergence orders $\frac{1}{4}^-$ and $\frac{1}{8}^-$ in $L^2$- and $H^1$-norms, respectively. The observed $H^1$-order is close to $\frac{1}{8}$, which is consistent with the optimality of the $H^1$-bound for initial data in $H^{5/4}$. The observed $L^2$-order is about $\frac{5}{8}$, which is significantly higher than the predicted one. This suggests that the $L^2$-bound might not be sharp for this type of potential.

\begin{figure}[htbp]
    \centering
    \includegraphics[width=0.9\textwidth]{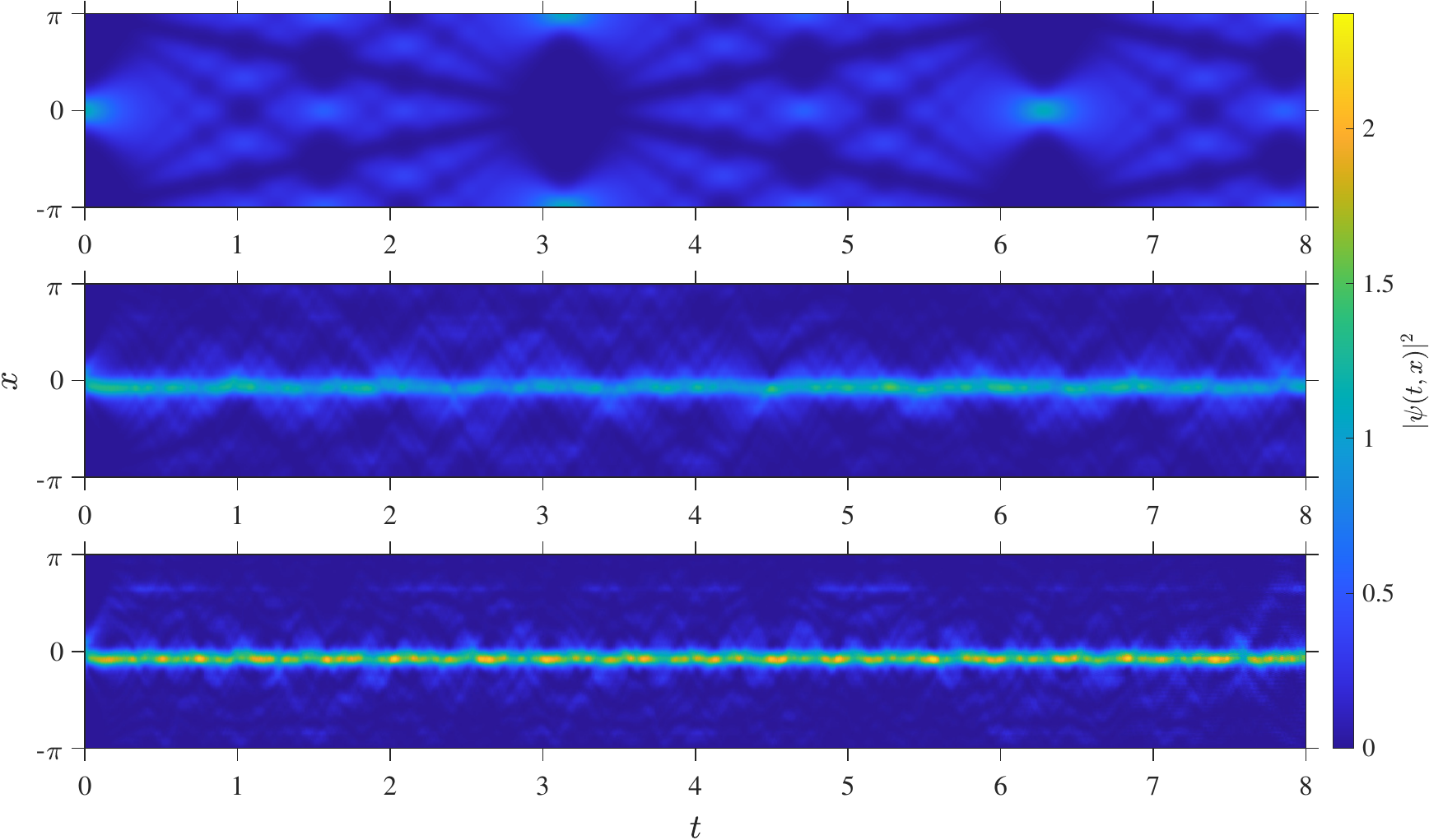}
    \caption{Evolution of the density $|\psi(t,x)|^2$ for the Schr\"odinger equation with the white noise potential $\xi=\mu\eta$ with $\mu=0,2,4$ (from top to bottom).}
    \label{fig:localization}
\end{figure}

Finally, we present a numerical experiment illustrating Anderson localization \cite{dumaz2024AndersonLocalization1d}. To exclude the effect of the nonlinearity, we set $\beta=0$ in \eqref{eq:nlse}, and we take the potential $\xi = \mu \eta$, where $\eta$ is a realization of the white noise and $\mu\geq 0$ measures the strength of the disorder. The initial datum is the centered wave packet
\begin{equation*}
    \psi_0(x) = C_\nu \exp(\nu (\cos x -1)),
\end{equation*}
where $\nu>0$ controls the width of the wave packet and $C_\nu$ is the normalization constant such that $\|\psi_0\|_{L^2} = 1$. We take $\nu=4$, the mesh size $h=\pi/2^{15}$, the time step $\tau=2^{-16}$ and the final time $T=8$. Figure~\ref{fig:localization} compares the evolution of the density $|\psi(t,x)|^2$ for $\mu=0,2,4$, where the same realization of the white noise is used in the two disordered cases. For $\mu=0$, the initially concentrated wave packet spreads over the periodic domain and then exhibits revivals. For $\mu=2$ and $\mu=4$, the density remains concentrated near its initial position over the whole simulated time interval, indicating that the random potential suppresses the spreading of the wave packet. These results illustrate disorder-induced localization.


\section{Conclusions}\label{sec:conclusions}

We have established $L^2$- and $H^1$-norm error estimates of the filtered exponential wave integrator (EWI) applied to the one-dimensional cubic nonlinear Schr\"odinger equation (NLSE) with white noise and other distributional potentials, i.e., $\xi\in\mathcal{C}^{-\alpha}(\mathbb{T})$ with $0<\alpha<1$. Under Assumptions~\ref{assump1} and~\ref{assump2}, and for initial data in $H^{2-\alpha}$, we have proved uniform $H^1$-norm bounds for the numerical solution and convergence of order $(1-\alpha)^-$ and $\frac{1}{2}(1-\alpha)^-$ in $L^2$- and $H^1$-norms, respectively.  To the best of our knowledge, this work is the first to provide a complete stability and convergence analysis of an implementable numerical scheme for the NLSE with a spatial white noise potential. Numerical results confirm our theoretical results. The analysis combines shifted mass and energy norms with discrete normal form corrections that exploit oscillatory cancellations, and provides a framework for the stability and convergence analysis of EWIs for dispersive partial differential equations with random and/or distributional potentials including the spatial white noise potential.


\section*{Acknowledgment}
We thank Chushan Wang and Shuigen Liu for their valuable suggestions. This work was partially supported by the Ministry of Education of Singapore under its AcRF Tier 1 funding grant A-8003584-00-00 (W. Bao).

\end{document}